\documentclass{ws-jaa}
\usepackage{amsmath}
\usepackage{amssymb}
\usepackage[sort,compress]{cite}
\usepackage{url}
\usepackage{hyperref}
\usepackage{xcolor}
\usepackage{float}
\usepackage{comment}
\makeatletter
\def\trimmarks{}
\makeatother
\newtheorem{note}{Note}

\providecommand{\Z}{\mathbb{Z}}

\providecommand{\Q}{\mathbb{Q}}

\providecommand{\Lnax}{L_n^{(\alpha)}(x)}
\providecommand{\nLnax}{\mathcal{L}_n^{(\alpha)}(x)}
\providecommand{\Np}{\mathrm{NP}_p\left(\nLnax\right)}

\begin{document}   
\markboth{Das, Nair}{Irreducibility of generalised Laguerre polynomials with half-integer parameters over large intervals}
\title{Irreducibility of generalised Laguerre polynomials with half-integer parameters over large intervals}

\author{Drishya T. Das and Saranya G. Nair}

\address{
Department of Mathematics, BITS Pilani K K Birla Goa campus, Zuarinagar,\\ Goa
403726, India\\
\email{p20230030@goa.bits-pilani.ac.in}
\email{saranyan@goa.bits-pilani.ac.in}}

\maketitle

\begin{abstract}
We investigate the irreducibility of the generalised Laguerre polynomials
$$L_n^{(\alpha)}(x) = \frac{1}{n!}\sum_{j=0}^{n} \binom{n}{j}(n+\alpha)(n+\alpha-1)\cdots(j+\alpha+1)(-x)^j$$ over $\mathbb Q$
for half-integer parameters $\alpha = u + \frac{1}{2}$, where \(u\) is a non-negative integer. Extending previous results that established irreducibility for $0 \leq u \leq 45$, we prove that $L_n^{(u+\frac{1}{2})}(x)$ is irreducible for every positive integer $n$ and every integer $u$ in the range $45 < u \leq 1000$. Our approach combines Newton polygon techniques with estimates for the greatest prime factors of products of consecutive terms in an arithmetic progression to eliminate factors of degree at least two. To exclude the linear factors, we investigate the arithmetic properties of the zeroes of these polynomials. Using an upper bound for the largest zero, together with restrictions on the prime divisors and congruence conditions satisfied by any potential integer zero of a suitable normalised polynomial, we substantially restrict the possible linear factors. We then reduce the remaining cases to finitely many exponential Diophantine equations, which are treated using Thue equations.
\end{abstract}
\ccode{2020 Mathematics Subject Classification: 33Cxx, 33C45, 11R09, 11A41, 11N05, 11D59}
\section{Introduction}
    For $n\in\mathbb{Z}^{+}$ and $\alpha\in\mathbb{R}$, the generalised Laguerre polynomial of degree $n$ is defined by
        \begin{equation}\label{glp}
        L_n^{(\alpha)}(x)=\frac{1}{n!}\sum_{j=0}^{n}\binom{n}{j}(n+\alpha)(n-1+\alpha)\cdots(j+1+\alpha)(-x)^j.
        \end{equation}
    These polynomials were studied by P\'{o}lya and Szeg\H{o} \cite{polya_szego} and have since been studied extensively for their applications in numerical analysis, quantum mechanics and quadrature theory, as well as for their algebraic, analytic and combinatorial properties. For $\alpha>-1$, they form a family of orthogonal polynomials on $(0,\infty)$ with respect to the weight function $x^{\alpha}e^{-x}$. In particular, all their zeros are real and positive. They also satisfy a second-order differential equation and a three-term recurrence relation, and admit determinantal and combinatorial representations; see \cite{szego,viennot_monograph,das_komatsu_nair}. In this paper, we study the irreducibility of these polynomials over $\mathbb{Q}$.

    The investigation of the irreducibility and Galois groups of $L_n^{(\alpha)}(x)$ was initiated by I. Schur in a series of papers \cite{schur_1929_1, schur_1929_2, schur_1930, schur_1931}. By analysing prime ideal factorisations in the ring of integers of a number field $\mathbb Q(\gamma)$, where $\gamma$ is a root of the polynomial, Schur established the irreducibility of $L_n^{(0)}(x)$ and $L_n^{(1)}(x)$ for all $n \ge 1$, along with several related families.  His results, together with the subsequent work of Gow \cite{gow} and Filaseta, Kidd and Trifonov \cite{filaseta_kidd_trifonov}, contributed to an explicit construction of polynomials with alternating Galois groups. Gow showed that, for even $n>2$, the Galois group of $L_n^{(n)}(x)$ is $A_n$ provided that $L_n^{(n)}(x)$ is irreducible. Filaseta, Kidd and Trifonov proved that $L_n^{(n)}(x)$ is irreducible when $n>2$ and $n\equiv2\pmod4$, whereas for $n\equiv0\pmod4$, it is either irreducible or has a linear factor and an irreducible factor of degree $n-1$. More recently, Banerjee \cite{banerjee} proved that, for all sufficiently large $n\equiv0\pmod4$, the polynomial $L_n^{(n)}(x)$ has no linear factor. The problem of ruling out linear factors will also play an important role in the present work.
    
    An important method for proving the irreducibility of a polynomial over $\mathbb{Q}$ is to study the $p$-adic valuations of its coefficients. The classical Sch\"onemann-Eisenstein criterion \cite{schonemann,eisenstein} is a well-known example, and Dumas's theory of Newton polygons \cite{dumas} provides a generalisation of this approach. Several developments of valuation-theoretic irreducibility criteria have been obtained by Khanduja and her collaborators, including Khanduja and Saha \cite{khanduja_saha}, Jhorar and Khanduja \cite{jhorar_khanduja}, Khanduja and Khassa \cite{khanduja_khassa}, and Bishnoi and Khanduja \cite{bishnoi_khanduja}. In particular, Jindal and Khanduja \cite{jindal_khanduja_schur} used $\phi$-Newton polygons to extend Schur's irreducibility theorem for truncated exponential polynomials by replacing powers of $x$ with powers of a polynomial $\phi(x)$. They also generalised the result of Filaseta and Trifonov \cite{jindal_khanduja_bessel,filaseta_trifonov_bessel}concerning the irreducibility of Bessel polynomials. These two families are closely related to the generalised Laguerre polynomials. In fact, the truncated exponential polynomial occurs as a special case when $\alpha=-n-1$, since
        \[
        L_n^{(-n-1)}(x)=(-1)^n\sum_{j=0}^{n}\frac{x^j}{j!}.
        \]
    Similarly, the Bessel polynomials $y_n(x)$ are related to the generalised Laguerre polynomials through
        \[
        y_n(x)=(-1)^n n!\left(\frac{x}{2}\right)^n
        L_n^{(-2n-1)}\left(\frac{2}{x}\right).
        \]
    Thus, the irreducibility problems for truncated exponential and Bessel polynomials can also be viewed within the broader framework of generalised Laguerre polynomials. These connections further illustrate the importance of Newton polygon methods in studying the irreducibility of such polynomial families.
    
    In the case of generalised Laguerre polynomials, Filaseta \cite{filaseta_all_but_finite_bessel} developed a Newton polygon criterion for irreducibility by combining Dumas's Newton polygon method with sharp estimates on primes in arithmetic progressions. Subsequently, Filaseta and Lam \cite{filaseta_lam} proved that for any fixed rational number $\alpha$ that is not a negative integer, $L_n^{(\alpha)}(x)$ is irreducible for all sufficiently large $n$. For rational parameters
        \begin{align}\label{alpha}
        \alpha = u + \frac{a}{d}, \qquad u, a \in \mathbb{Z},
        \end{align}
    with $a = 0$ when $d = 1$ and $1 \le a < d$, $\gcd(a,d) = 1$ when $d > 1$, the products $(n+\alpha)(n-1+\alpha)\cdots(j+1+\alpha)$ appearing in the coefficients of $L_n^{(\alpha)}(x)$ reduce to products of consecutive terms in an arithmetic progression. Consequently, the slopes of the associated Newton polygons depend on the prime divisors of these progressions, transforming the irreducibility problem into a problem with prime distribution and Diophantine equations.  More recently, Jakhar, Kotyada and Mukhopadhyay \cite{jakhar_srinivas_mukhopadyay_philaguerre} studied extended Laguerre polynomials associated with a polynomial $\phi(x)$ and obtained results analogous to those of Filaseta and Lam.

    Apart from Filaseta and Lam's asymptotic theorem, explicit irreducibility results for all $n \ge 1$ over explicit parameter ranges have been obtained for $d \le 4$. In the integer case, that is when $d=1$ and $\alpha=u$, irreducibility was established for $0\leq\alpha\leq10$ by Filaseta, Finch, and Leidy \cite{filaseta_finch_leidy}, extended to $0\leq\alpha\leq50$ by Laishram and Shorey \cite{laishram_shorey_integer}, and recently to $0\leq\alpha\leq1000$ by Das, Dutta, Laishram, and Nair \cite{das_dutta_laishram_nair}. Motivated by this recent extension of the irreducibility range for integer parameters, we investigate whether a similar extension can be obtained for half-integer parameters. In the present paper, we restrict ourselves to the classical case $\phi(x)=x$ and consider the first non-integral family, corresponding to $d=2$ in \eqref{alpha}, that is,
        \[
        \alpha=u+\frac{1}{2}.
        \]
    
    \noindent
    The cases $u=-1$ and $u=0$ are related to the Hermite polynomials through
        \[
        H_{2n}(x)=(-1)^n2^{2n}n!L_n^{(-1/2)}(x^2),\qquad
        H_{2n+1}(x)=(-1)^n2^{2n+1}n!xL_n^{(1/2)}(x^2).
        \]
    Schur \cite{schur_1931} established irreducibility results for these special cases. Subsequently, Laishram, Nair and Shorey \cite{laishram_nair_shorey_halfinteger} proved that $L_n^{(u+\frac{1}{2})}(x)$ is irreducible for $1\leq u\leq45$ and all positive integers $n$, except for $(u,n)=(10,3)$. In this paper, we extend this result to $45<u\leq1000$. More precisely, we prove that \(L_n^{(u+\frac{1}{2})}(x)\text{ is irreducible over }\mathbb{Q}\) for every positive integer $n$ and every integer $u$ with $45<u\leq1000$.

    Throughout the paper, irreducibility always means irreducibility over $\mathbb{Q}$, and as a factor of degree $k$ implies a factor of degree $n - k$, we restrict to $1 \le k \le n/2$. We assume that $u,n\in\mathbb{Z}^{+}$ and $\alpha=u+\frac12$. We now state our main results.

    \begin{theorem}\label{Main Theorem}
        Let $45< u\leq 1000$. Then for $\alpha=u+\frac{1}{2}$, $\Lnax$ is irreducible over $\mathbb Q$.  
    \end{theorem}
    \noindent
    We first consider the cases $n=2$ and $n=3$. The following result establishes the irreducibility of $L_n^{(\alpha)}(x)$ for these degrees for all positive integers $u$, without any upper bound on $u$, except for the single case $(u,n)=(10,3)$. This will allow us to assume $n\geq4$ in the subsequent arguments.
    \begin{theorem}\label{n=2, 3}
        Let $\alpha=u+\frac{1}{2}$, where $u\in\mathbb Z^+$. Then $L_2^{(\alpha)}(x)$ is irreducible over $\Q$ for all $u\geq 1$. Moreover $L_3^{(\alpha)}(x)$ is irreducible over $\mathbb Q$ except for $u=10$.
    \end{theorem}
    To prove our result, we first consider factors of degree $k$, where $1\leq k\leq n/2$. We study the Newton polygons of a suitable integral normalisation of $L_n^{(u+\frac{1}{2})}(x)$ and obtain restrictions on the slopes of their edges. Using estimates for the greatest prime factors of products of consecutive integers and consecutive odd integers, we eliminate factors of degree $k\geq7$. For $2\leq k\leq6$, we use more precise information on the prime divisors and the valuations of the coefficients, together with finite computations, to rule out factors of these degrees. Thus, it remains to exclude linear factors.

    To deal with linear factors, we study the integer zeros of the normalised Laguerre polynomial, whose leading coefficient $\pm1$. Using Newton polygons and congruence arguments, we obtain restrictions on the prime divisors of such a zeros. We also use the positivity of the zeros and an upper bound for the largest zero to restrict their possible values. Inspired partly by the work of Banerjee \cite{banerjee}, we combine these restrictions with exponential Diophantine equations, which are reduced to finitely many Thue equations and treated by explicit computation. This enables us to exclude the remaining linear factors and complete the proof of irreducibility.
    Let $\alpha=u+\frac{1}{2}$, where $u\in\Z^+$. Then 
    \begin{align*}
        \Lnax&=\frac{1}{2^nn!}\sum\limits_{j=0}^n\binom{n}{j}(-x)^j2^j\prod\limits_{i=j+1}^n(1+2(u+i)).
    \end{align*}

   \noindent We define $2^nn!L_n^{(\alpha)}\left(\frac{x}{2}\right)=\nLnax$. Then 
   \begin{align}\label{newLn}
        \nLnax=\sum\limits_{j=0}^n{(-1)^j}a_jx^j,\ \text{where},\ a_j=\binom{n}{j}(2u+2j+3)\cdots(2u+2n+1).
    \end{align}
    
    \noindent Thus $\nLnax \in \mathbb{Z}[x]$ is monic up to sign. Hence, by Gauss's lemma, its irreducibility over $\mathbb{Q}$ is equivalent to its irreducibility over $\mathbb{Z}$. Moreover, $L_n^{(\alpha)}(x)$ has a factor of degree $k$ if and only if $\nLnax$ has a factor of degree $k$. In particular, since $\nLnax$ has leading coefficient $\pm 1$, any linear factor over $\mathbb{Q}$ gives an integer root.

    \begin{proposition}\label{zero}
        Let $n, u>1$ be integers, and set $\alpha = u + \tfrac{1}{2}$.
        Let $\xi$ be an integer zero of $\nLnax$. Then $\xi$ is odd, $\operatorname{Rad}(2u+2n+1)\mid\xi$,
        $\operatorname{Rad}\left(\frac{n}{2^{\nu_2(n)}}\right)\mid\xi$, and there exists integers $d_1, d_2$, which are divisors of $n-1$ and $2u+2n-1$ respectively such that, 
        \begin{align*}
           \xi=4n+2u-1+ \frac{(n-1)(2u+2n-1)}{d_1d_2}\gamma,
           \quad \gamma\in\Q.
        \end{align*}
        Moreover, if $(n-1, 2u+2n-1)=1$, then $\gamma\in2\Z$ and if $\gamma\neq 0$, then
        $d_1d_2 > \frac{n-1}{3}.$
    \end{proposition}

    In Section 2, we introduce the preliminaries, and in Section 3, we prove Theorem \ref{n=2, 3}. The primary irreducibility criterion needed for the proof of Theorem \ref{Main Theorem} is outlined in Section 4. In Section 5, we establish the proof of Theorem \ref{Main Theorem} for $k \geq 2$. Then, in Section 6, we prove Proposition \ref{zero} and finalise the proof of Theorem \ref{Main Theorem}. All calculations were performed using SageMath.

    \section{Preliminary Lemmas} 

    \subsection{Notations}
    Let $p$ be a prime and $m$ be a non-zero integer. We define the $p$-adic valuation $\nu_p(m)$ to be the unique integer $e \ge 0$ such that $p^{e}\mid m$ but $p^{e+1}\nmid m$; we write $\nu_p(m)=e$ and $p^e\parallel m$. We also set $\nu_p(0)=\infty$. Further, we define 
    $$\mathcal{S}(m):=\{p: p\text{ prime, } p\mid m\}\quad \text{and}\quad \omega(m):=|\mathcal{S}(m)|,$$ where $\omega(m)$ is the number of distinct prime divisors of $m$ and    
    \begin{align*}
        \omega_p(m):=\#\{\,q : q \mid m, q\text{ prime } \text{ and } q \ge p\,\}.
    \end{align*}
    \noindent
    Let $P(m)$ denote the largest prime factor of $m$, with the convention that $P(1)=1$. We define the radical of an integer, $\operatorname{Rad}(m)$ as $\operatorname{Rad} (m)=\prod\limits_{p\mid m,\ p\ prime}p$, and hence it is the largest square-free integer dividing $m$.  Further, for $l,d\in \mathbb N$, we define $$\Delta(m,d,l):=m(m+d)\cdots(m+(l-1)d).$$ 
    Moreover, for $d=1$, we denote $\Delta(m,1,l):=\Delta(m,l).$
    For a real number $x$, we define $\lceil x\rceil$ to be the least integer greater than or equal to $x$ and $\lfloor x\rfloor$ to be the greatest integer less than or equal to $x$.

    \subsection{\texorpdfstring{$p$-adic valuations}{p adic valuations}}
    
    We now state an immediate consequence of Lucas' Theorem \cite{lucas} and a well-known result due to Legendre \cite[Ch. 17, p. 263]{Hasse}.
    \begin{lemma}\label{lucas-legendre}
    Let $p$ be a prime.
    \begin{itemize}
        \item[(i)] For non-negative integers $m$ and $m'$ with $m\geq m'$, if $p\mid m$ and $p\nmid m'$, then
        $$\nu_p\left(\binom{m}{m'}\right)\geq 1.$$
        \item[(ii)] For $m\in\mathbb N$,
        $$\nu_p(m!)=\frac{m-\sigma_p(m)}{p-1},$$
        where $\sigma_p(m)=\sum\limits_{i=0}^ra_i$ is the sum of the digits in the base-$p$ expansion of $m$,  with $m=\sum\limits_{i=0}^ra_ip^i$ and $0\leq a_i<p$.
    \end{itemize}
    \end{lemma}

    \begin{lemma}\label{valuation of consecutive odd integers}
        For an odd prime $p$, positive integers $m, j$ and $m$ odd, $\nu_p(\Delta(m,2,j))\leq \max\{\nu_p(m+2i):0\leq i\leq j-1\}+\nu_p((j-1)!)$.
    \end{lemma}
    \begin{proof}
        Consider $\nu_p(\Delta(m,2,j))$ and let $V:=\nu_p(m+2i_p)=\max\{\nu_p(m+2i):0\leq i\leq j-1\}$. If $p^e\mid (m+2i)$, then $p^e\mid (m+2i_p)$ for all $0\leq i\leq j-1$ and hence $p^e\mid (i-i_p)$ as $\gcd(2,p)=1$. Therefore 
        \begin{align*}
            \nu_p(\Delta(m,2,j))=\nu_p(i_p!)+V+\nu_p((j-1-i_p)!)\leq V+\nu_p((j-1)!).
        \end{align*} 
    \end{proof}

    The following result is due to Laishram and Shorey \cite[Theorem 1(a)]{laishram_shorey_GPF}.

    \begin{lemma}\label{2k+13}
        Let $x,k$ be positive integers. If $k \ge 2$ and $x \ge \max(2k+13,\, \tfrac{541}{262}\,k)$, then $P(\Delta(x-k+1,k)) > 2k$.
    \end{lemma}

    The following result is due to Laishram, Nair and Shorey \cite[Theorem 4]{laishram_nair_shorey_halfinteger}.

    \begin{lemma}\label{GPF}
        Let $k \geq 2$, $m > 2k$ and $m$ is odd. Then
        $$
            P(\Delta(m, 2, k)) > \begin{cases} 
            3.5k & \textit{if } m \leq 2.5k, \\ 
            4k & \textit{if } m > 2.5k, \\ 
            4.7k & \textit{if } m > 3.5k, \\ 
            5k & \textit{if } m > 3.5k \textit{ unless } 76 \leq k \leq 149 \textit{ or } 152 \leq k \leq 155, \\ 
            6k & \textit{if } m > 4.5k \textit{ and } k \leq 38. 
            \end{cases}
        $$
        except for $(m, k) \in T$, where 
        \begin{align*}
            T = \{&(5, 2), (7, 2), (25, 2), (33, 2), (75, 2), (243, 2), (11, 3),(117, 3), (9, 4), (15, 4), (19, 4), (21, 4),\\
            &(115, 4), (13, 5), (19, 5), (17, 6), (15, 7), (21, 8), (37, 8),(19, 9), (41, 9), (87, 19), (89, 19), (81, 23)\}.\end{align*}
    \end{lemma}
   
    C. St{\o}rmer in his paper \cite{stormer} proposed and proved that the number of integers such that $P(n(n-1))\leq m$ for some $m\in\mathbb Z^+$ is finite. Following that, Lehmer in \cite[Table 1A] {lehmer}  listed all the integers $n$ such that $P(n(n-1))\leq p$, for each prime $p\leq 41$ and later, Luca and Najman \cite{najman_luca_x^2-1} extended this to $p\leq 100$. We will be using these results in the proof of Theorem \ref{Main Theorem}.
    The following consequence of results on consecutive smooth integers follows from \cite{najman}.
    \begin{lemma}\label{table-najman}
        For every integer $m>39$, $P(\Delta(m,8))\geq 47$ and for every integer $m>40$, $P(\Delta(m,7))\geq 47$.
    \end{lemma}
    We now state a computational lemma required in the proof of Theorem \ref{Main Theorem}. The assertion follows by an exhaustive verification of the positive odd integers $93\leq t\leq 2013$ using exact integer factorisation.
    \begin{lemma}\label{computationallemma}
        Let $93\leq t\leq 2013$ be a positive odd integer. Then for distinct primes $p,q$, the following holds:
        \begin{itemize}
            \item[(i)]  There do not exist distinct primes $p,q\ge 17$ such that
            $p^2\mid t$, and $q^2\mid (t-4)$. 
        
            \item[(ii)] There do not exist distinct primes $p,q\geq 13$ such that $p^2\mid t$ and $q^2\mid (t-2)$.
            
            \item[(iii)] There do not exist distinct primes $p,q\geq 5$ such that $p^3\mid t$ and $q^2\mid (t-2)$ or $p^4\mid t$ and $q^2\mid (t-4)$.
        
            \item[(iv)] There do not exist distinct primes $p,q\geq 7$ such that $p^3\mid t$ and $q^2\mid (t-4)$. 
        \end{itemize}
    \end{lemma}

    Next, we introduce the concept of Newton polygons.

   \subsection{Newton polygon}
    Let $f(x) = \sum\limits_{j=0}^{n} a_j x^j \in \mathbb{Z}[x]$ with $ a_0 a_n \ne 0 $. Let $p$ be a prime and 
    $$S := \{ (0, \nu_p(a_n)), (1, \nu_p(a_{n-1})), \ldots, (n-1, \nu_p(a_1)), (n, \nu_p(a_0)) \},$$ a set of points in the extended plane. Then the Newton polygon of $f(x)$ with respect to $p$ is the lower edges of the convex hull formed by the points in $S$ starting from $(0,\nu_p(a_n))$ and ending at $(n,\nu_p(a_0))$ and is denoted by $NP_p(f(x))$.
    We now state a well-known result by Dumas \cite{dumas} and an immediate consequence of it.
    \begin{lemma}\label{dumas}
        Let $ g(x) $ and $ h(x) $ be in $ \mathbb{Z}[x] $ with $ g(0)h(0) \ne 0 $, and let $ p $ be a prime. Let $ l $ be a non-negative integer such that $ p^l $ divides the leading coefficient of $ g(x)h(x) $ but $ p^{l+1} $ does not. Then the edges of the Newton polygon for $ g(x)h(x) $ with respect to $ p $ can be formed by constructing a polygonal path beginning at $ (0, l) $ and using translates of the edges in the Newton polygons for $ g(x) $ and $ h(x) $ with respect to the prime $ p $ (using exactly one translate for each edge). Necessarily, the translated edges are translated in such a way as to form a polygonal path with the slopes of the edges increasing.
    \end{lemma}
   \begin{corollary}\label{cor-dumas}
        Let $f(x)\in \mathbb{Z}[x]$ be a polynomial of of degree $n$ with $f(0)\neq 0$. Let $p$ be a prime. Suppose $f(x)=g_1(x)g_2(x)\cdots g_r(x)$ for $g_i(x)\in \mathbb{Z}[x]$ (are not necessarily irreducible) for $1\le i \le r$. Let $S_1= \{ (\Tilde{x_0},y_0), (\Tilde{x_1},y_1),(\Tilde{x_2},y_2),\ldots,(\Tilde{x_t},y_t) \}$ be the complete set of lattice points (points with integral coordinates) with $0=\Tilde{x_0}< \Tilde{x_1} < \Tilde{x_2} < \cdots < \Tilde{x_t}$. Let $b_j=\Tilde{x_j}-\Tilde{x}_{j-1}$ for $1 \le j \le t$. For each $j$ there exists exactly one $i$ such that $\epsilon_{i,j}\in \{0,1\}$ and $\deg(g_i)=\sum\limits_{j=1}^{t}\epsilon_{i,j}b_j$.
    \end{corollary}
    The following result is proved by Filaseta, Finch and Leidy \cite[Lemma 2.3]{filaseta_finch_leidy}. 
    \begin{lemma}\label{fil1}
        Let $k$ be a positive integer such that $k\leq \frac{m}{2}$, $g(x)=\sum\limits_{j=0}^m a_jx^j\in\mathbb Z[x]$ and $p$ be a prime such that $p\nmid a_m$, $p\mid a_j$ for all $j\in\{0,1,\cdots,m-k\}$, and the right-most edge of the Newton polygon for $g(x)$ with respect to $p$ has slope $<\frac1k$. Then for any integers $b_0,b_1,\cdots,b_m$ with $|b_0| = |b_m| =1$, the polynomial $f(x)=\sum\limits_{j=0}^m a_jb_jx^j$ cannot have a factor in $\mathbb Z[x]$ of degree $k$.
    \end{lemma}

    Consider $NP_p\left(\nLnax\right)$.
    Let $n>n-r_1>n-r_2>\cdots>0$ be the $x$-coordinates of the vertices of $\Np$. Note that $r_1$ will be the length of the right-most edge. For $j>j'$, we denote the slope of the edge joining the points $(n-j, \nu_p(a_j))$ and $(n-j',\nu_p(a_{j'}))$ by $\phi_{(j,j')}(p)$. Then 
    \begin{equation}\label{phijj'}
    \begin{aligned}
        \phi_{(j, j')}(p)&= \frac{1}{(j-j')}\nu_p\left(\frac{\binom{n}{j'}\Delta(2j'+2u+3, 2, n-j')}{\binom{n}{j}\Delta(2j+2u+3,2,  n-j)}\right)\\       &=\frac{\nu_p(\Delta(2u+2j'+3,2,j-j'))+\nu_p\left(\binom{n}{j'}\right)- \nu_p\left(\binom{n}{j}\right)}{j-j'}.
    \end{aligned}
    \end{equation}
        
    \noindent   
    If $j'=0$, we simply denote $\phi_{(j,0)}(p)$ by $\phi_j(p)$. We also denote $\phi^{(i)}$ for the $i^{th}$ edge from the right. Then the slope of the edge joining $(n-j, \nu_p(a_{j}))$ and $(n, \nu_p(a_0))$, 
    \begin{align}\label{phij}
         \phi_j(p)=\phi_{(j,0)}(p)=\frac{\nu_p(\Delta(2u+3,2, j))-\nu_p(\binom nj)}{j},
    \end{align} and the slope of the right-most edge of $\Np$ is 
    \begin{align*}
        \phi^{(1)}=\phi_{r_1}(p)=&\max\limits_{1\leq j\leq n}\phi_j(p).
    \end{align*}

    The next lemma is obtained from \cite[Corollary 1.3]{laishram_nair_shorey_halfinteger},  by substituting $G_n^{(\alpha)}(x)=\Lnax$.
    \begin{lemma}\label{u-le-1.35k}
        Let $\alpha=u+\frac{1}{2}$ and $u\geq 1$. Suppose $\nLnax$ has a factor of degree $k$ where $2\leq k\leq \frac{n}{2}$, then $u>1.35k-0.5$ except for $(u,n)=(1,121)$. 
    \end{lemma}
    
    \begin{lemma}\label{choice of prime}
        Let $p$ be an odd prime, $u,k,n$ be positive integers with $u\geq 1$ and $1\leq k\leq \frac{n}{2}$. Suppose that for some $0 \leq i < k$, $p\mid (n-i)(2u+2n-2i+1)$. Then $p\mid a_{j}$  for every $0\leq j\leq n-k$, where $a_j$ is as in \eqref{newLn}.
    \end{lemma}
    \begin{proof}
        We have, $a_j = \binom{n}{j}\prod\limits_{i=j+1}^n(2u+2i+1)$. Let $p\mid (2u+2n-2i+1)$ for some $0\leq i<k$. Then the factor $2u+2n-2i+1$ occurs in $\prod\limits_{n-k+1}^n(2u+2i+1)$. For every $0\leq j\leq n-k$, we have $j+1\leq n-k+1$ and therefore this factor also occurs in $ \prod\limits_{j+1}^n(2u+2i+1)$. Thus $p\mid a_j$ for all $0\leq j\leq n-k$.
        
        Now assume that $p\mid (n-i)$. If $n-j\geq p$, then the product $\prod\limits_{i=j+1}^n(2u+2i+1)$ contains at least $p$ consecutive terms of an arithmetic progression with common difference $2$. As $\gcd(2,p)=1$, one of these terms is divisible by $p$ and hence $p\mid a_j$.
        Let $n-j<p$. Then $n\geq n-i\geq n-k+1\geq j+1$ and as $\binom{n}{j}=\binom{n}{n-j}$ and $\binom{n}{n-j}=\dfrac{n(n-1)\cdots(j+1)}{(n-j)!}$, $p\mid \binom{n}{n-j}$ for $0\leq j\leq n-k$. Thus $p\mid a_j$ for $0\leq j\leq n-k$.
    \end{proof}

\section{Proof of Theorem \ref{n=2, 3}}
         Consider $\mathcal{L}_2^{(\alpha)}(x)=x^2-2(2u+5)x+(2u+5)(2u+3)$. $\mathcal{L}_2^{(\alpha)}(x)$ is reducible if and only if it has an integer root. That is, if and only if the discriminant of the polynomial is a perfect square and hence if and only if $2(2u+5)$ is a perfect square. But $2(2u+5)\equiv 2\pmod{4}$, which is a contradiction since all squares are either $0\pmod{4}$ or $1\pmod{4}$.
    
        \noindent
         Consider $\mathcal{L}_3^{(\alpha)}(x)=-x^3+3(2u+7)x^2-3(2u+7)(2u+5)x+(2u+7)(2u+5)(2u+3)$. Let $A=2u+7$ and $F(x)=x^3-3Ax^2+3A(A-2)x-A(A-2)(A-4)$. Then $\nLnax=-F(x)$.
        Let $p\mid A$ and $\beta=\nu_p(A)$. Since $A$ is odd, $p$ is an odd prime and $p\nmid(A-2)(A-4)$. Hence the points in $NP_p(F(x))$ are $\{(0,0), (1,\beta+\delta_p), (2,\beta+\delta_p), (3,\beta)\}$ where $$\delta_p=\begin{cases}
            1&\text{if }p=3,\\
            0&\text{if }p>3.
        \end{cases}$$
        \noindent
        Then $NP_p(F(x))$ consists of a single edge with horizontal length $3$ and slope $\frac{\beta}{3}$. By Lemma \ref{dumas}, if $F(x)$ has a linear factor, then the slope of the edge corresponding to that factor must be $\frac{\beta}{3}$. Since the slope of a monic linear polynomial with non-zero integer root is an integer, we obtain $3\mid \beta$. Since this holds for every prime divisor of $A$, we have $2u+7=m^3$ for some positive odd integer $m$.
        Suppose $(x-\xi)$ is a factor of $F(x)$, where $\xi\in\mathbb Z\backslash\{0\}$. Then we have
        $$\nu_p(\xi)=\frac{\nu_p(A)}{3}=\frac{3\nu_p(m)}{3}=\nu_p(m),$$
        for every $p\mid m$. Thus $m\mid \xi$. Let $\xi=ms_0$ for some $s_0\in\mathbb Z\backslash\{0\}$.
        Notice that $F(x)=(x-A)^3-6A(x-A)-8A$. As $F(\xi)=0$ and $A=m^3$, we have $(\xi-m^3)^3-6m^3(\xi-m^3)-8m^3=0$. As $\xi=ms_0$, $\xi-m^3=ms_0-m^3=m(s_0-m^2)=ms$, for some $s\in \mathbb Z$. Thus, $m^3s^3-6m^3(ms)-8m^3=0,$ dividing by $m^3$, we obtain
$s(s^2-6m)=8$. Hence
$s\in\{\pm1,\pm2,\pm4,\pm8\}$.
        Further, $m=\frac{s^3-8}{6s}$. As $m>0$ and $s\in\Z$, the only integer solution for $(s,m)$ is $(-4, 3)$. That is, $2u+7=A=m^3=27$  implying $u=10$ and $\xi=-4\times 3+27=15$. It is clear that $F(x)=(x-15)(x^2-66x+1035)$. Hence, the proof.

\section{Main Lemmas}
    
    Let $p$ be an odd prime. Consider $\Delta(2u+3, 2, p)=\prod\limits_{i=1}^p(2u+2i+1)$. Since $\gcd(2,p)=1$, the congruence $2u+2i+1\equiv 0\pmod{p}$ has exactly one solution for $1\leq i\leq p$.  Let $j_p$ be the unique  integer $1\leq j_p\leq p$, $p\mid (2u+2j_p+1)$. We define $v_p:=\nu_p(2u+2j_p+1)\geq 1$ and $2u+2j_p+1=t_0p^{v_p}$. Then there exist a unique even integer $t_1$ such that $1\leq t_1<2p$ and $t_0+t_1\equiv 0\pmod{p}.$
    Further, note that,    
    \begin{equation}\label{x1j0}
        \phi_j(p)\leq 0\quad \text{for } j<j_p.
    \end{equation}     
    
    Throughout the remainder of this paper, we fix these definitions of $ j_p$,$ v_p$, $ t_0$, and $t_1$.

    \begin{lemma}\label{gamma lemma}
        Let $u,n\in\mathbb Z^+$, $1\leq k\leq\frac{n}{2}$ and $p$ be an odd prime. Let $\alpha=u+\frac{1}{2}$. Suppose for some integer $c_p\geq 2$, 
        \begin{equation}\label{Main equation}
            p\geq 1+c_pk\quad\text{and}\quad 2u+p^2<(p-1)p^{c_p}.
        \end{equation}
        Then for $\gamma=\nu_p(t_0+2)$,  $$\gamma(p-1)\leq (c_p-1)p^{v_p}\quad\text{and}\quad c_p\geq v_p.$$
    \end{lemma}
    \begin{proof}
        Let $\gamma = \nu_p(t_0+2)$. Since $2u+2j_p+1=t_0p^{v_p}$ and $j_p \leq p,$ by \eqref{Main equation}, we have, $$t_0=\frac{2u+2j_p+1}{p^{v_p}}\leq\frac{(p-1)p^{c_p}-p^2+2p}{p^{v_p}}<(p-1)p^{c_p-v_p}.$$ As $t_0\geq 1$, we obtain $c_p\geq v_p.$ Hence $t_0+2\leq (p-1)p^{c_p-v_p}+1$. 
        Suppose first that $c_p =v_p$. Then $t_0 <p-1$. Therefore  $\gamma= \nu_p(t_0+2) \leq 1 \leq c_p-1$. If $c_p> v_p$, then $(p-1)p^{c_p-v_p}+1<p^{c_p-v_p+1}$ and $\gamma\leq c_p-v_p \leq c_p-1$. Thus, in both cases, $\gamma\leq c_p-1$.
        Since $v_p \geq 1,$ we have $p-1 <p^{v_p}$. Consequently, $\gamma(p-1)\leq (c_p-1)p^{v_p}.$
        
    \end{proof}

    By Lemmas \ref{choice of prime} and \ref{fil1}, we have, if $\nLnax$ has a factor of degree $k$, $1\leq k\leq\frac{n}{2}$, then for every odd prime $p\mid\Delta(n-k+1,k)\cdot\Delta(2u+2n-2k+3,2,k)$, we must have $\phi^{(1)}=\phi_{r_1}(p)\geq \frac{1}{k}$. In particular, by \eqref{x1j0}, we obtain $r_1\geq j_p$.
    The next lemma precisely works in this case and derives more information about the length $r_1$ of the right-most edge.

    \begin{lemma}\label{Main Lemma}
        Let $u, n \in \mathbb{Z}^+$, $1 \leq k \leq \frac{n}{2}$, and let $p$ be an odd prime.
        Let $\alpha = u + \tfrac{1}{2}$.
        Suppose that \eqref{Main equation} holds for some integer $c_p\geq 2$.
        Assume that the slope of the right-most edge of $\Np$, $\phi^{(1)}=\phi_{r_1}(p)\geq \frac{1}{k}$,
        then $r_1 = j_p<p$. Moreover, if $\Np$ has a second edge from the right, then its slope satisfies $\phi^{(2)} < \dfrac{1}{k}.$
    \end{lemma}
    
    \begin{proof}
    
        By \eqref{x1j0}, we have $r_1 \geq j_p$.  Put $M=\max\{ j_p + \tfrac{t_1}{2}p^{v_p}, p^{v_p}+p\}.$ By Lemma \ref{gamma lemma}, we have $v_p \leq c_p.$ We first prove that
        \begin{align}\label{claim1}
         \phi_j(p) < \dfrac{1}{k}, \ \text{for} \ M \leq j \leq n.
        \end{align}
        Suppose, on the contrary, that $\phi_j(p) \geq \dfrac{1}{k}$ for some $j \geq M$. Write $j = j_p + i$. Then $i \geq \tfrac{t_1}{2}\,p^{v_p}$. Let
        $$
        v=\max_{0\leq h\leq i}
        \nu_p(2u+2j_p+2h+1).
        $$
        By the definition of $t_1$, we have $v > v_p \geq 1$ and hence $v \geq 2$. By Lemma \ref{valuation of consecutive odd integers} with $m=2u+2j_p+1$ and $j=i$, and by Lemma \ref{lucas-legendre} (ii) with $m=i-1$, we get \begin{align*}
        \frac{1}{k}\leq 
          \phi_j(p)
          &\leq \frac{\nu_p(\Delta(2u+3,2,j))}{j} =\frac{\nu_p(\Delta(2u+2j_p+1,2,i+1))}{j} < \frac{v}{j}+ \frac{\nu_p(i!)}{i}< \frac{v}{j} +\frac{1}{p-1}.
        \end{align*}
        Since $p \geq 1 + c_pk$, this implies 
        \begin{equation}\label{c-1v}
          \frac{c_p-1}{p-1}j \leq \left(\frac{1}{k} - \frac{1}{p-1}\right)j < v.
        \end{equation} By definition of $v,$ there exists an integer $h$ with $0 \leq h \leq i$ such that $p^v$ divides $2u+2j_p+2h+1$. Thus, we get $j \geq j_p + h \geq \tfrac{p^v - 2u - 1}{2}\geq \tfrac{p^v +p^2- (p-1)p^{c_p}}{2}$.
        As $j \geq  p^{v_p}+p$, inequality \eqref{c-1v} gives $v>\frac{c_p-1}{p-1}j\geq  \frac{c_p-1}{p-1}\cdot(p^{v_p}+p)\geq c_p$. Further, using $j\geq \frac{p^v-2u-1}{2}$, \eqref{Main equation} and $c_p\geq 2$, we have $$v > \frac{(c_p-1)(p^v-2u-1)}{2(p-1)} \geq \frac{(p^{v}+p^2-(p-1)p^{c_p})}{2(p-1)}\geq \frac{p^v+p^2-(p-1)p^{v-1}}{2(p-1)}=\frac{p^{v-1}+p^2}{2(p-1)}.$$
        That is,  $2v(p-1)>p^{v-1}+p^2$, which is impossible for all $p\geq 3$ and $v\geq 2$. Thus \eqref{claim1} follows.
        
        Now, suppose that $r_1>j_p$. Since $\phi_{r_1}(p)$ is the largest slope, we have $\phi_{r_1}(p)\geq\phi_{j_p}(p)$. Therefore,
        \begin{equation}\label{phidef}
        \phi_{(r_1,j_p)}(p)=\frac{r_1\phi_{r_1}(p)-j_p\phi_{j_p}(p)}{r_1-j_p}\\
        =\phi_{r_1}(p)+\frac{j_p}{r_1-j_p}\bigl(\phi_{r_1}(p)-\phi_{j_p}(p)\bigr)\\
        \geq\phi_{r_1}(p)\geq\frac{1}{k}.
        \end{equation}
        Further, by \eqref{claim1}, we have $r_1<M$. We now prove that for every integer $j \leq n$ satisfying $j_p<j<M$, at least one of the following inequalities holds:
        \[
        \phi_j(p)<\frac{1}{k} \quad\text{or}\quad \phi_{(j,j_p)}(p)<\frac{1}{k}.
        \]
        Taking $j=r_1$ would then contradict \eqref{phidef}, and hence would imply $r_1=j_p$.
        First suppose that $j<j_p+\frac{t_1}{2}p^{v_p}.$ Hence $i < \frac{t_1}{2}p^{v_p}.$ By the definitions of $t_0$ and $t_1$, we have $\nu_p(2u+2j_p+2h+1)=\nu_p(h)$ for every $1\leq h\leq i$. Consequently, when $i <\frac{t_1}{2}p^{v_p}$, we have
        \begin{align}\label{2u+2jp+3=i}
        \text{when} \quad i <\frac{t_1}{2}p^{v_p},\quad \nu_p\bigl(\Delta(2u+2j_p+3,2,i) \bigr)=\nu_p(i!).
        \end{align}
        If $j<p$, then using $ \binom{n}{h+1}=\binom{n}{h}\frac{n-h}{h+1},$ we have $\nu_p\left(\binom{n}{h+1}\right)-\nu_p\left(\binom{n}{h}\right)=\nu_p(n-h)\geq 0$ for $j_p\leq h<j$, since $h+1<p$.
        Summing over $h$ from $j_p$ to $j-1$, we obtain
        $$
        \nu_p\binom{n}{j}
        -\nu_p\binom{n}{j_p}
        =\sum_{h=j_p}^{j-1}\nu_p(n-h)\geq 0.
        $$
        Further, since $j_p<j<p$, none of the terms of $\Delta(2u+2j_p+3,2,j-j_p)$ is divisible by $p$. Therefore, $$
        \phi_{(j,j_p)}(p)
        =\frac{\nu_p\binom{n}{j_p}
        -\nu_p\binom{n}{j}}{j-j_p}
        \leq 0<\frac{1}{k}.
        $$
        If $j\geq p$ and $i<p$, then $j=j_p+i<j_p+p$. Since $p\mid(2u+2h+1)$ if and only if $h\equiv j_p\pmod p,$
        the only term divisible by $p$ among the first $j$ terms of $\Delta(2u+3,2,j)$ is the term corresponding to $h=j_p$. Hence $
        \nu_p(\Delta(2u+3,2,j))=v_p.$ Therefore, by Lemma \ref{gamma lemma} and \eqref{Main equation}, we have
        \begin{align*}
        \phi_j(p)
        &=\frac{v_p-\nu_p\binom nj}{j}\leq\frac{v_p}{j}
        \leq\frac{c_p}{p}
        <\frac{1}{k}.
        \end{align*}
        Finally, suppose that $i\geq p$. Since $j=j_p+i$ and $j_p\leq p$, we have $j\leq i+p$. Further, $ \Delta(n-j+1,i) =i!\binom{n-j_p}{i},$ and hence $\nu_p(\Delta(n-j+1,i))\geq\nu_p(i!).$ As $i<\frac{t_1}{2}p^{v_p}$, by \eqref{2u+2jp+3=i}, we have $\nu_p(\Delta(2u+2j_p+3,2,i))=\nu_p(i!).$
        Therefore, using \eqref{phijj'}, Lemma \ref{lucas-legendre} (ii), $c_p\geq2$ and \eqref{Main equation}, we obtain
        \begin{align*}
        \phi_{(j,j_p)}(p) &\leq
        \frac{\nu_p(j!)-\nu_p(j_p!)}{i} \leq\frac{\nu_p(j!)}{i}\leq\frac{\nu_p((i+p)!)}{i}<\frac{i+p}{i(p-1)}\\ & \leq\frac{2}{p-1}
        \leq\frac{c_p}{p-1}
        \leq\frac{1}{k},
        \end{align*}
        It remains to consider $ j_p+\frac{t_1}{2}p^{v_p}\leq j<M.$ This interval can be non-empty only if $\left(\frac{t_1}{2}-1\right)p^{v_p}<p-j_p.$ Since $p^{v_p}\geq p$ and $0\leq p-j_p<p$, this is possible  only when $t_1=2$ and $j_p<p$.
        Consequently, $M=p^{v_p}+p,\quad p^{v_p}\leq i=j-j_p, \quad j<p^{v_p}+p.$Then $\nu_p\bigl( \Delta(2u+2j_p+3,2,i) \bigr)=\nu_p(t_0+2)+\nu_p(p^{v_p}!)=\gamma+\nu_p(p^{v_p}!).$ Moreover, since $p^{v_p}\leq i$ and $j<p^{v_p}+p$, we have $ \nu_p(j!)\leq\nu_p(p^{v_p}!) \leq\nu_p(i!).$ It follows from \eqref{phijj'} that
        \begin{align*}
        \phi_{(j,j_p)}(p)
        &\leq \frac{\gamma+\nu_p(p^{v_p}!)}i< \frac{\gamma}{p^{v_p}} +\frac{1}{p-1}\leq \frac{c_p-1}{p-1} +\frac{1}{p-1}\leq\frac{1}{k},
        \end{align*} where we used Lemma \ref{gamma lemma}.
        Thus, for every $j_p<j<M$, either $\phi_j(p)< \frac{1}{k}$ or $\phi_{(j,j_p)}(p)<\frac{1}{k}$. Taking $j=r_1$ contradicts \eqref{phidef}. Hence $ r_1=j_p.$ Since $\frac{1}{k} \leq\phi_{j_p}(p) \leq\frac{v_p}{j_p},$ we obtain $j_p\leq kv_p\leq kc_p\leq p-1.$ Therefore $j_p<p$.
    
        Finally, suppose that $\Np$ has a second edge from the right. Since $r_1=j_p$ and $r_2>r_1$, this edge joins the vertices with $x$-coordinates $n-j_p$ and $n-r_2$, where $r_2>j_p$. Assume that its slope satisfies $\phi^{(2)}=\phi_{(r_2,j_p)}(p)\geq\frac{1}{k}$. Since $r_1=j_p$ and the slopes of the edges are decreasing from the right, we have $\phi_{j_p}(p)= \phi^{(1)}> \phi^{(2)}$. Thus,
        \begin{align*}
        \phi_{r_2}(p)
        &=\frac{j_p\phi_{j_p}(p) +(r_2-j_p)\phi^{(2)}}{r_2}\geq\phi^{(2)} \geq\frac{1}{k}.
        \end{align*} 
        As $
        \phi^{(2)}=\phi_{(r_2,j_p)}(p) \geq\frac{1}{k}$, if $r_2\geq M$, this contradicts
        \eqref{claim1}.
        If $j_p<r_2<M$, the estimates above show that either $\phi_{r_2}(p)< \frac{1}{k}$ or $\phi_{(r_2,j_p)}(p)<\frac{1}{k}$, again a contradiction. Consequently, $\phi^{(2)}<\frac{1}{k}.$ This completes the proof.
    \end{proof}
    
\begin{lemma}\label{Main Lemma 2}
    Let $\alpha=u+\frac{1}{2}$, $1 \leq k \leq \frac{n}{2}$, and let $p$ be an odd prime.
    Suppose there exists an integer $c_p\geq 2$ where \eqref{Main equation} holds and that $\mathcal{L}_n^{(\alpha)}(x)$ has a factor of degree $k$. Then $$r_1 = j_p \quad\text{and} \quad \phi^{(2)}<\frac{1}{k} \ \text{if a second edge exists}.$$
    Further, we have the following:
    \begin{itemize}
      \item[(i)] If $p \mid  (n-l_p)$ for some  $0 \leq l_p \leq k-1$ and $\nu_p(n-l_p)=u_p$, then   $j_p \geq l_p+1$, $v_p \geq u_p + 1$ and $$\phi^{(1)}=\frac{v_p-u_p}{j_p}\geq \frac{1}{k}.$$
       
      \item[(ii)]
      If $p \mid (2u+2n-2m_p+1)$ for some  $0 \leq m_p \leq k-1$, then $k\leq m_p + j_p < p$, and $$\phi^{(1)}=\dfrac{v_p}{j_p} \geq \dfrac{1}{k}.$$
    
    \end{itemize}
    
    \noindent
    In both cases, if $\phi^{(1)} = \frac{a}{b}$ with $\gcd(a,b) = 1$,
    then
    $k  \in  \bigl\{\,\beta b, \beta b+1, \ldots, \beta b+\delta\,\bigr\}$
    for some integer $1 \leq \beta \leq \dfrac{r_1}{b}$ where 
    $$
      \delta  = 
      \begin{cases}
        l_p & \text{in (i)},\\
        m_p            & \text{in (ii)}.
      \end{cases}
    $$
    
\end{lemma}
    
\begin{proof}
        Suppose $\nLnax$ has a factor of degree $k$. By Lemma \ref{choice of prime}, if $p\mid \Delta(n-k+1,k)\cdot\Delta(2u+2n-2k+3,2,k)$, we have $p\mid a_{j}$ for $0\leq j\leq n-k$, then by Lemma \ref{fil1}, we can assume that $\phi_{r_1}(p)\geq \frac{1}{k}$. Hence, Lemma \ref{Main Lemma} follows. 
        
\noindent
        \textbf{Proof of (i):}
        
\noindent
        Suppose $j_p \leq l_p$. By Lemma \ref{Main Lemma}, $r_1 = j_p$ and $\phi^{(2)} < \tfrac{1}{k}$. By Corollary \ref{cor-dumas},
        \begin{equation*}
          k = \sum_{i=1}^{t} \epsilon_i b_i, \quad \epsilon_i \in \{0,1\},
        \end{equation*}
        where $b_i = \widetilde{x}_i - \widetilde{x}_{i-1}$ are the horizontal lengths between consecutive lattice points of $\Np$. Since $p \mid (n-l_p)$ and $p \mid (2u+2j_p+1)$ with $0 \leq j_p \leq l_p \leq k-1$, we have $p \mid (2u+2n-2(l_p-j_p)+1)$, so $\nu_p(a_{n-j})=0$ for $j \leq l_p-j_p$ and $\nu_p(a_{n-j})>0$ for $j \geq l_p-j_p+1$. Thus, the initial zero-sloped edge of $\Np$ has horizontal length $l_p-j_p$. So $\tilde{x_i}=i$ and $b_i=1$ for $0 \leq i \leq l_p-j_p$, and
        \begin{equation}\label{equationk}
          k = \sum_{i=1}^{l_p-j_p}\epsilon_i + \sum_{i=l_p-j_p+1}^{t}\epsilon_i b_i.
        \end{equation}
        Every edge other than the rightmost and the zero-sloped one has positive slope $< \tfrac{1}{k}$, so the horizontal distance between any two of its lattice points exceeds $k$, forcing $\epsilon_i = 0$ for $l_p-j_p+1 \leq i < r$ (where $r$ indexes the right-most edge). Then \eqref{equationk} gives $k \leq l_p - j_p + j_p = l_p < k$, a contradiction.
        Hence $j_p \geq l_p+1$ and $\phi^{(1)}=\dfrac{v_p-u_p}{j_p}$. As $\phi^{(1)}\geq \frac{1}{k}$, we have  $v_p > u_p$. 
    
\noindent
    \textbf{Proof of (ii):}

\noindent
        Suppose $m_p+j_p\geq p$. Then $j_p+k>p$ as $m_p<k$. Let $l_p=m_p+j_p-p\leq k-1$ and let $u_p=\nu_p(n-l_p)$. So this case reduces to 1. Then we have $\phi^{(1)}=\frac{v_p-u_p}{j_p}\geq \frac{1}{k}$. Then, by Lemma \ref{gamma lemma}, we have, $j_p+k\leq v_pk\leq c_pk\leq p-1$, which is a contradiction as $j_p+k>p$. Therefore, $m_p+j_p<p$.     
        Then, we have $p\mid (n-l_p)$ with $l_p=m_p+j_p$, where $0\leq l_p<p$.
        Since $j_p\leq l_p$, $r_1 = j_p$ and $\phi^{(2)} < \tfrac{1}{k}$ by Lemma \ref{Main Lemma}, $\phi^{(1)}=\frac{v_p}{j_p}\geq \frac{1}{k}$. Since $p \mid (n - l_p)$ and as $m_p < l_p$, the zero-sloped edge of $\Np$ has length $m_p$, giving $b_i = 1$ for $0 \leq i \leq m_p$. By the same argument as above (with $m_p$ in place of $l_p$),
        $k = \sum\limits_{i=1}^{m_p}\epsilon_i + \sum\limits_{i=m_p+1}^{t}\epsilon_i b_i,$ and every non-right-most, non-zero-sloped edge contributes $b_i > k$, so $\epsilon_i=0$ for $m_p+1 \leq i < r$ (where $r$ indexes the right-most edge). Thus $k \leq m_p + j_p$. 
    
        Now, let $\phi^{(1)}=\frac{a}{b}$, $\gcd(a,b)=1$. Let the length of the zero-sloped edge in $\Np$ be $\delta$. Then we have $b_i=1$ for $0\leq i\leq \delta$, and the horizontal distance between lattice points on the rightmost edge is a multiple of $b$. By Corollary \ref{cor-dumas}, $k = \sum\limits_{i=1}^{\delta}\epsilon_i + \beta b, \quad \beta b \leq r_1,$ so $k \in \{\beta b, \beta b+1, \ldots, \beta b+\delta\}$ for some $1 \leq \beta \leq \tfrac{r_1}{b}$. Now, for (i), $\delta=l_p$; for (ii), $\delta=m_p$.
\end{proof}

\noindent
    Throughout the reminder of the paper, whenever $p|\Delta(n-k+1,k)$, we write $$p^{u_p}\parallel (n-l_p)\ \text{where}\ 0\leq l_p\leq k-1.$$

\begin{lemma}\label{pmax1+2k}
    Let $\alpha=u+\frac{1}{2}$, $45<u \leq 1000$ and $1\leq k \leq \frac{n}{2}$. If $\nLnax$ has a factor of degree $k$, then $P(\Delta(n-k+1,k)) < \max\{2k+1, 47\}$. Further, if $p\geq \max\{2k+1, 47\}$ and $p\mid \Delta(2u+2n-2k+3,2,k)$, then $p\leq n-k$.
\end{lemma}

\begin{proof}
        Assume that $\nLnax$ has a factor of degree $k$. Let $p\geq \max\{2k+1, 47\}$ be an odd prime. Since $u\leq 1000$ and $p\geq 47$, we have $2u+p^2<(p-1)p^2$. Also, $p\geq 2k+1$. Thus \eqref{Main equation} holds with $c_p=2$. Moreover, since $1\leq j_p\leq p$, we have $2u+2j_p+1\leq 2u+2p+1<p^2$, as $(p-1)^2\geq 46^2=2116>2002\geq 2u+2$. Since $p\mid (2u+2j_p+1)$, we have $v_p=1$.
        
        Suppose $p \mid \Delta(n-k+1,k)$. Then $p\mid (n-l_p)$ for some $0\leq l_p\leq k-1$. Thus, $u_p=\nu_p(n-l_p)\geq 1$. By Lemma \ref{Main Lemma 2}(i), $v_p\geq u_p+1\geq 2$, which is a contradiction since $v_p=1$. Hence $P(\Delta(n-k+1,k)) < \max\{2k+1, 47\}$.
        
        Now let $p\mid \Delta(2u+2n-2k+3, 2, k)$. Then for some $0\leq m_p\leq k-1$, $p\mid (2u+2n-2m_p+1)$. By Lemma \ref{Main Lemma 2}(ii), $k\leq m_p+j_p<p$ and $\frac{v_p}{j_p}\geq \frac{1}{k}$. Since $v_p=1$, we have $j_p\leq k$. Consequently, $m_p+j_p\leq 2k-1<n$ and hence $n-m_p-j_p>0$. As $p\mid (2u+2j_p+1)$, subtracting the two divisibility relations give $p\mid 2(n-m_p-j_p)$ and since $p$ is odd, $p\mid (n-m_p-j_p)$. Therefore $p\leq n-(m_p+j_p)\leq n-k$.
\end{proof}
    
\section{Proof of Theorem \ref{Main Theorem} for non linear factors}
    \begin{lemma}\label{nofactor7}
       Let $k\geq 7$, $n\geq 2k$, $45< u\leq 1000$ and $\alpha=u+\frac{1}{2}$. Then $\nLnax$ has no factor of degree $k$.
    \end{lemma}
    \begin{proof}
        Assume that $\nLnax$ has a factor of degree $k$. 
        Let $$M_k=\max\left\{2k+13, \frac{541}{262}k\right\}.$$ Therefore by using Lemma \ref{2k+13}, we have, $$\text{if } n\geq  M_k, \text{ then }P(\Delta(n-k+1,k))\geq 2k+1.$$ 

        Let $k\geq 23$. Then $2k\leq n<M_k$ by Lemma \ref{pmax1+2k}. By Lemma \ref{u-le-1.35k}, we have $u\geq 1.35k-0.5$. Since $n \geq 2k$, it follows that $2u+2n-2k+3\geq 2.7k-1+2k+3>4.7k$. Thus, by Lemma \ref{GPF}, $\Delta(2u+2n-2k+3,2,k)$ has a prime divisor $p>4.7k$. In particular, $p\geq \max\{2k+1, 47\}$. On the other hand, by Lemma \ref{pmax1+2k}, we have $p\leq n-k<M_k-k< 4.7k$, a contradiction.
        
        Let $7\leq k\leq 22$. Then $\max\{2k+1, 47\}=47$. Since $k\geq 7$, we have $P(\Delta(n-k+1,k))\geq P(\Delta(n-6,7))$. If $n>46,$ then $n-6>40,$ and by Lemma \ref{table-najman}, we obtain $$P(\Delta(n-k+1,k))\geq P(\Delta(n-6,7))\geq 47,$$ contradicting Lemma \ref{pmax1+2k}. Hence $n\leq 46$. Now, suppose that a prime $p \geq 47$ divides $\Delta(2u+2n-2k+3,2, k)$. By Lemma \ref{pmax1+2k}, we have $p\leq n-k\leq 46-7=39$, a contradiction. Therefore, $P(\Delta(2u+2n-2k+3,2, k))\leq 43$. Suppose that $8\leq k\leq 22$. Since $2u+2n-2k+3>4.7k$, by Lemma \ref{GPF}, $\Delta(2u+2n-2k+3,2,k)$ has a prime divisor $p>6k\geq 48$. This contradicts the earlier bound. Thus, the only remaining case is $k=7$. 
        Since $14 \leq n\leq 46$ and $45 < u\leq 1000$, we have $109\leq 2u+2n-2k+3\leq 2081$. A direct computation for all odd integers $109 \leq m \leq 2081$ shows that  $P(\Delta(m, 2, k))> 47$.
\end{proof}

\begin{lemma}\label{p>pk}
    Let $45<u\leq 1000$ and $1\leq k\leq 6$ be integers. For each $k$, there exists a prime $p_k$ such that for each prime $p\geq p_k$, there exists an integer $c_p\geq 2$  such that
    $$p\geq 1+c_pk\quad\text{and}\quad 2u+p^2<(p-1)p^{c_p},$$
    where $p_k$ is given by
    \begin{table}[H]
    \begin{center}
    \scalebox{0.7}{
    \begin{tabular}{|c|c|c|c|c|c|c|}
    \hline
      $k$   & $1$&$2$&$3$&$4$&$5$&$6$  \\
       \hline
       $p_k$  & $5$ &$7$&$11$&$13$&$17$&$17$\\
       \hline
    \end{tabular}}
    \end{center}
    \caption{$p_k$ corresponding to $1\leq k\leq 6$.}
    \label{table:p_k}
    \end{table}
\end{lemma}
\begin{proof}
        For each prime $p\geq 5$, let $c_p$ be the least positive integer such that $2u+p^2<(p-1) p^{c_p}$ holds for all integers $45<u\leq 1000$.
        We have,
        \begin{center}
            \scalebox{0.7}{\begin{tabular}{|c|c|c|c|}
            \hline
             $p$&$\geq 17$& $7\leq p\leq13$ &$5$  \\
             \hline
              $c_p$   & $2$&$3$ & $4$\\
              \hline
            \end{tabular}}
        \end{center}
        As $p_k\geq 1+c_pk$ for each $k$, we have \eqref{Main equation} satisfied for all $p\geq p_k$. 
\end{proof}

\begin{lemma}\label{divisors of 2u+2i+1}
    Let $1 \leq k \leq 6$, $n \geq 2k$ and $45<u\leq 1000$.  Let $\alpha=u+\frac{1}{2}$ and let $p$ be a prime with $p \mid \Delta(2u+2n-2k+3,2,k)$. If $\nLnax$ has a factor of degree $k$, then the following holds:

    \begin{itemize}
    \item [(i)]
    If $p \geq 47$, then
    $p  \parallel  \Delta(2u+3,2,k)\quad\text{and}\quad
    p  \mid  \Delta(n-2k+1,\,k). $

    \item [(ii)] Let $p_k$ be as in the Table \ref{table:p_k}. If $p_k\leq p\leq43$ for $1\leq k\leq 6$, then $p  \mid  \Delta(2u+3,2,k)$; or $p^2  \mid  \Delta(2u+5, 4, k)$; or $p^3  \mid  \Delta(2u+7,6,k)$; or $p^4  \mid  \Delta(2u+5,4,2k).$

    \end{itemize}
       
\end{lemma}
\begin{proof}
        Assume that $\nLnax$ has a factor of degree $k$. Let $p\mid (2u+2n-2m_p+1)$ for some $0\leq m_p\leq k-1$. If $p\geq p_k$, then by Lemma \ref{p>pk}, there exists an integer $c_p\geq2$ satisfying \eqref{Main equation}. Hence, Lemma \ref{Main Lemma 2}(ii) applies. 
    
\noindent
        (i) Let $p\geq 47$. Suppose that $v_p\geq 2$. Since $j_p \leq p,$ we have $p^2\leq 2u+2j_p+1\leq 2u+2p+1$, which implies $p^2-2p-1\leq 2u\leq 2000$. This is impossible, since $p \geq 47$ gives $p^2-2p-1\geq 2114$. Hence $v_p=1$. By Lemma \ref{Main Lemma 2}(ii), we have $$k\leq m_p+j_p<p, \quad \frac{v_p}{j_p}\geq \frac{1}{k}.$$ Since $v_p=1,$ we obtain $j_p\leq k$ and consequently, $k\leq m_p+j_p\leq 2k-1$. Thus, as $p >k$ and $v_p=1$, we have $p\parallel \Delta(2u+3, 2,k)$. Further, since $p|(2u+2n-2m_p+1)$ and $p|(2u+2j_p+1),$ we obtain $p\mid (n-(m_p+j_p))$. As $k \leq m_p+j_p \leq 2k-1$, it follows that $p\mid\Delta(n-2k+1,k)$.
    
\noindent
        (ii) Let $p_k\leq p\leq 43,$ where $1\leq k\leq 6$. Since $p_k\geq 5$ and $u\leq 1000$, we have $2u+2j_p+1 \leq 2000+2p+1 <p^5$ and hence $v_p\leq 4.$ By Lemma \ref{Main Lemma 2}(ii), we have $k\leq m_p+j_p<p$  and $j_p\leq v_pk$. Hence $k<(v_p+1)k$. Suppose first that $\gcd(v_p,j_p)=1$. By Lemmas \ref{p>pk} and \ref{Main Lemma 2} (ii), we have $j_p\leq k$. Hence, $p\mid \Delta(2u+3, 2,k)$. Let $\gcd(v_p, j_p)>1$.
        If $v_p=2$, we have $2\leq j_p\leq 2k$, $j_p$ even, then  $p^2\mid \Delta(2u+5, 4,k)$.  If $v_p=3$, we have, $3\leq j_p\leq 3k$, $3\mid j_p$ and hence $p^3\mid \Delta(2u+7, 6, k)$. If $v_p=4$, we have, $2\leq j_p\leq 4k$, $2\mid j_p$ and hence $p^4\mid \Delta(2u+5, 4, 2k)$. 
\end{proof}

\begin{lemma}\label{k<7=>n divisor}
    Let $1 \leq k \leq 6$, $n \geq 2k$, $45 < u \leq 1000$ and $\alpha=u+\frac{1}{2}$.
    Let $p$ be a prime with $p \mid \Delta(n-k+1, k)$ and let $\nLnax$ has a factor of degree $k$. Then $p \leq 43$.
    Moreover, let $p_k$ be as in the Table \ref{table:p_k} and then
    $$\text{for }\ p_k\leq p\leq 43,\ p^2\mid \Delta\left(2u+2\left(k-\left\lceil\frac{k}{2}\right\rceil\right)+3,2, \left\lceil\frac{k}{2}\right\rceil\right)\  \text{or }\ p^3\mid \Delta(2u+5, 4,k)\ \text{or }\ p^4\mid \Delta(2u+7, 6, k).$$

    Additionally,  \begin{align*}
        \nu_p(\Delta(n-k+1,k))\leq\begin{cases}
            1&\text{if } \max\{p_k,13\}\leq p\leq 43,\\
            2&\text{if } p=11,\ k\leq 3,\\
            2&\text{if } p=7,\ k\leq 2,\\
            3&\text{if } p=5,\ k=1.
        \end{cases}
    \end{align*}

    Furthermore, for $p\geq \max\{p_k,13\}$, $\omega_{p}(\Delta(n-k+1,k))\leq 1$ and $\omega_{7}(\Delta(n-k+1,k))\leq 1$ for $k=2$ and $\omega_{5}(n)\leq 1$ for $k=1$ except when $u=611$ with $5\cdot 7\mid n$. In the exceptional case, $\omega_5(n)=2$.

\end{lemma}

\begin{proof}
        By Lemma \ref{pmax1+2k}, since $\max\{2k+1,47\}=47$ for $1\leq k\leq 6$, we have $P\bigl(\Delta(n-k+1,k)\bigr)\leq 43$.
        Suppose $\gcd(v_p-u_p,j_p)=1$. By Lemma \ref{Main Lemma 2} (i), $k\in\{j_p,j_p+1,\dots,j_p+l_p\}$, that is, $j_p\leq k\leq j_p+l_p$. This yields the following correspondence between $k$, $l_p$, and $j_p$:
    
        \begin{table}[H]
        \centering
        \renewcommand{\arraystretch}{1.2}
        \setlength{\tabcolsep}{6pt}
        \scalebox{0.7}{\begin{tabular}{|c||c|cc||ccc||cccc||ccccc||cccccc|}
        \hline
        \textbf{$k$}    & $1$ &\multicolumn{2}{c||}{$2$} & \multicolumn{3}{c||}{$3$} & \multicolumn{4}{c||}{$4$} & \multicolumn{5}{c|}{$5$}& \multicolumn{6}{c|}{$6$} \\
        \hline
        \textbf{$l_p$}  & $0$  & $0$ & $1$ & $0$ & $1$ & $2$ & $0$ & $1$ & $2$ & $3$ & $0$ & $1$ & $2$ & $3$ & $4$ &$0$&$1$&$2$&$3$&$4$&$5$ \\
        \hline
        \textbf{$j_p$} & $1$& $2$ & $2$ & $3$ & $2,3$ & $3$ & $4$ & $3,4$ & $3,4$ & $4$ & $5$ & $4,5$ & $3,4,5$ & $4,5$ & $5$&$6$&$5,6$&$4,5,6$&$4,5,6$&$5,6$&$6$\\
        \hline
        \end{tabular}}
        \caption{Values of $j_p$ corresponding to $k$ and $l_p$.}\label{Table with jp lp}
        \end{table}
    
        \noindent\textbf{Case $\max\{p_k,13\}\leq p\leq 43$.}
        Since $p \geq 13$ and $u \leq 1000,$ we have $2u+2j_p+1\leq 2000+2p+1<p^3.$ Hence $v_p\leq 2$. Further, by Lemma \ref{Main Lemma 2}(i), we have $v_p\geq u_p+1$ with $u_p\geq 1$. Consequently, $v_p=2, u_p=1.$
        Thus $v_p-u_p=1$ and  $\gcd(v_p-u_p,j_p)=1$.  Hence, $p\parallel\Delta(n-k+1,k)$ for all $1\leq k\leq 6$. Therefore, from Table \ref{Table with jp lp} for each range of $k$, the first part of the statement follows.

        \noindent\textbf{Case $p=11$, $k\leq 3$.} Since $u \leq 1000,$ we have $v_p\leq 3$. As $u_p<v_p$ by Lemma \ref{Main Lemma 2}(i), we obtain $\nu_p\bigl(\Delta(n-k+1,k)\bigr)=u_p\leq 2$. Suppose that $\gcd(v_p-u_p,j_p)=1$. Then, by Table \ref{Table with jp lp}, $j_p=k$ for $k \leq 2$, whereas $j_p \in \{2,3\}$ for $k=3$. Since $v_p \geq 2$, it follows that $p^2\mid(2u+5)(2u+7)$ for $k=3$ and $p^2\mid(2u+2k+1)$ for $k\leq 2$. 
        Now suppose instead $\gcd(v_p-u_p,j_p)>1$. Since $v_p-u_p\leq 2$, this forces  $v_p=3$, $u_p=1$ and $j_p$ even, and by
        Lemma \ref{Main Lemma 2}(i) we have $j_p\leq 2k$. Thus, we have $p^3\parallel \Delta(2u+5,4,k)$.
        
        \noindent\textbf{Case $p=7$, $k\leq 2$.}
        As in the earlier cases, we get $v_p\leq 3$. Since $u_p<v_p$ we have $\nu_p\bigl(\Delta(n-k+1,k)\bigr)=u_p\leq 2$.
        If $\gcd(v_p-u_p,j_p)=1$, Table \ref{Table with jp lp} gives $p^2\mid(2u+2k+1)$. 
        If instead $\gcd(v_p-u_p,j_p)>1$, then since $v_p-u_p\leq 2$, equality $v_p-u_p=2$ forces $j_p$ even
        with $v_p=3$, $u_p=1$. Further, by Lemma \ref{Main Lemma 2} (i) $j_p\leq (v_p-u_p)k=2k$. Consequently,
        $p\parallel\Delta(n-k+1,k)$, and $p^3\mid\Delta(2u+5, 4, k)$.
    
        \noindent\textbf{Case $p=5$, $k=1$.}
        We have $v_p\leq 4$
        and $u_p<v_p$ give $\nu_p\bigl(\Delta(n-k+1,k)\bigr)\leq 3$.
        If $\gcd(v_p-u_p,j_p)=1$, Table \ref{Table with jp lp} gives $p^2\mid(2u+3)$. 
        Now suppose that $\gcd(v_p-u_p,j_p)>1$. Since $1 \leq v_p-u_p\leq 3$, we consider the following cases. If $v_p-u_p=2$, then $j_p$ is even. Further, by Lemma \ref{Main Lemma 2} (i), $j_p\leq (v_p-u_p)k= 2$. Thus $j_p=2$. Since $v_p\geq 3$, we obtain $p^3\mid (2u+5)$. If $v_p-u_p=3$, then $3\mid j_p$ and $j_p\leq (v_p-u_p)k=3$. Hence $j_p=3$. Since $v_p \leq 4$ and $u_p \geq 1,$ we have  $v_p=4$ and $u_p=1$. Consequently,    $p^4\mid(2u+7)$.
    
        Let $p=\max\{p_k,13\},$ and suppose that $\omega_p\bigl(\Delta(n-k+1,k)\bigr)\geq 2.$ Then there exist two distinct primes $q_1,q_2$ such that $q_1q_2\mid \Delta(n-k+1,k)$ and $q_1^2\mid (2u+2i+1)$, $q_2^2\mid (2u+2j+1)$ for some $k-\left\lceil\frac{k}{2}\right\rceil+1\leq i,j\leq k$ as  $u\leq 1000$ and $q_\ell^3>2u+5+4(k-1),\ \ell=1,2$. If $i=j$, then $q_1^2q_2^2\mid(2u+2i+1)$, which is impossible since $(q_1q_2)^2>13^4>2u+2k+1 \geq2u+2i+1.$ Hence $i\neq j$. Without loss of generality, we may assume that $i>j$. Then $i-j\leq \left\lceil\frac{k}{2}\right\rceil-1\leq 2.$ Taking $t=2u+2i+1$, by Lemma \ref{computationallemma} (i), (ii), no two distinct primes $q_1,q_2\geq17$ can satisfy the above divisibility conditions. Hence, at least one of $q_1,q_2$ must be $13$. Since $p_k=17$ for $k=5,6$, this implies $k\leq4$. Consequently, $i-j\leq \left\lceil\frac{k}{2}\right\rceil-1\leq 1.$ This possibility is also excluded by Lemma \ref{computationallemma}(ii). Therefore $\omega_p\bigl(\Delta(n-k+1,k)\bigr)\leq 1.$

        Let $k\leq 2$ and suppose that $\omega_{7}(\Delta(n-k+1,k))\geq 2$. Then there exist $2$ distinct primes $q_1,q_2\ge7$ such that $q_1q_2\mid \Delta(n-k+1,k)$. By the preceding case, each $q_\ell$, where $\ell=1,2$, satisfies either $q_\ell^2\mid (2u+2k+1)$ or $q_\ell^3\mid \Delta(2u+5,4,k)$. Since $q_1^2q_2^2>7^4>2u+5+4(k-1)>2u+2k+1$, no term occurring in these divisibility conditions can be divisible by both $q_1^2$ and $q_2^2$. Consequently, after interchanging $q_1$ and $q_2$ if necessary, we have
        \begin{align*}
            q_1^2\mid (2u+3), \ q_2^3\mid (2u+5)&\ \text{for}\ k=1,\\
            q_1^2\mid (2u+5), \  q_2^3\mid (2u+9)&\ \text{for}\ k=2.
        \end{align*}
        Taking $t=2u+5+4(k-1)$ these possibilities are excluded by Lemma \ref{computationallemma}  (iii), (iv). Therefore, $\omega_{7}(\Delta(n-k+1,k)) \leq 1$.

        Finally, let $k=1$ and suppose that $\omega_5(n)\geq 2$. Then there exist two distinct primes $q_1,q_2\geq 5$ such that $q_1q_2\mid n$. By the preceding cases, each $q_\ell$ satisfies at least one of
        $$
        q_\ell^2\mid(2u+3),\qquad
        q_\ell^3\mid(2u+5),\qquad
        q_\ell^4\mid(2u+7).$$
        Since $q_1^3q_2^3>5^6>2u+7>2u+5,$ the two primes cannot both satisfy the second or the third divisibility condition. Thus, after interchanging $q_1$ and $q_2$ if necessary, one of the following possibilities must hold:
        \begin{align*}
            &q_1^2q_2^2\mid (2u+3)\quad\text{or}\\
            &q_1^2\mid (2u+3)\ \text{and} \ q_2^3\mid (2u+5)\quad\text{or}\\
            &q_1^2\mid (2u+3)\ \text{and} \ q^4\mid (2u+7)\quad\text{or}\\
            &q_1^3\mid (2u+5)\ \text{and} \ q_2^4\mid (2u+7).
        \end{align*}  
        By Lemma \ref{computationallemma}(iii), (iv), the last three possibilities are excluded. Hence $q_1^2q_2^2\mid(2u+3).$ Since $2u+3\leq 2003$ and $q_1,q_2\geq 5$ are distinct primes, we must have $\{q_1,q_2\}=\{5,7\}.$ Thus $5^2 7^2=1225\mid(2u+3),$ which gives $u=611$. For $u=611$, we have
        $$
        2u+3=5^2 7^2,\qquad
        2u+5=3\cdot409,\qquad
        2u+7=1229.$$ 
        Since no other prime $q\geq 5$ satisfies any of the necessary divisibility conditions, we obtain $\omega_5(n)\leq 2.$ Hence equality is possible only when $u=611$ and $5\cdot7\mid n$. This completes the proof.
\end{proof}

\begin{lemma}\label{no factor 3-6}
    Let $n\geq 2k$, $45<u\leq 1000$ and $\alpha=u+\frac{1}{2}$. Then $\nLnax$ has no factor of degree $3\leq k\leq 6$.
\end{lemma}
\begin{proof}
        Let $\nLnax$ has a factor of degree $k$. By Lemma \ref{k<7=>n divisor}, we have $P(\Delta(n-k+1,k))\leq 43$ and
        $$\omega_{17}(\Delta(n-k+1,k))\leq 1\quad\text{for}\quad 5\leq k\leq 6,\quad \text{and}\quad
        \omega_{13}(\Delta(n-k+1,k))\leq 1\quad\text{for}\quad 3\leq k\leq4.$$
        By \cite[Corollary 6]{najman_luca_x^2-1}, we have an $n_k$ for each $k$ such that $P(\Delta(n-k+1,k))\geq 100$ for $n>n_k$. Furthermore, \cite{najman_luca_x^2-1} provides a complete list of integers with $P(\Delta(n-k+1,k))<100$. We use this list to find all integers with $P(\Delta(n-k+1,k))\leq 43$ and $\omega_{13}(\Delta(n-k+1,k))\leq 1$ for $3\leq k\leq 4$ and $\omega_{17}(\Delta(n-k+1,k))\leq 1$ for $5\leq k\leq 6$ by Lemma \ref{k<7=>n divisor}. Further, we have $\nu_p(\Delta(n-k+1,k))\leq 1$ for $p\geq \max\{p_k,13\}$ and $\nu_{11}(\Delta(n-k+1,k))\leq 2$ for $k=3$ by Lemma \ref{k<7=>n divisor}. A computation using this list gives $51$ distinct $n$ and $109$ pairs $(n,k)$. 
     
        Among these pairs of $(n,k)$, we find the pairs with $P(\Delta(n-2k+1,k))\leq 43$. Then, by Lemma \ref{divisors of 2u+2i+1}(i), we have $P(\Delta(2u+2n-2k+3,2,k))\leq 43$. An exhaustive computation over $45< u\leq 1000$ gives $600$ triplets $(u,n,k)$ satisfying this property. For these $(u,n,k)$, as they all have $P(\Delta(2u+2n-2k+3,2, k))\geq p_k$, we apply Lemma \ref{divisors of 2u+2i+1}(ii). As $u\leq 1000$, we have $p^3>2u+2p+1$ for $p\geq 13$ and hence $v_p\leq 2$ and similarly $11^4> 2u+23$ implying $v_{11}\leq 3$. That is, for $p\mid \Delta(2u+2n-2k+3,2,k)$, we have,
        \begin{align*}
        &\text{for } k\in\{5,6\} \ \text{ and }\ 17\leq p\leq 43, \ p\mid\Delta(2u+3, 2, k)\text{ or }p^2\mid \Delta(2u+5, 4, k),\\
        &\text{for } k=4 \ \text{ and }\ 13\leq p\leq 43, \ p\mid\Delta(2u+3, 2, k)\text{ or }p^2\mid \Delta(2u+5, 4, k),\\
        &\text{for } k=3 \ \text{ and }\ 11\leq p\leq 43, \ p\mid\Delta(2u+3, 2, k)\text{ or }p^2\mid (2u+5, 4, k)\ \text{ or } p^3\mid \Delta(2u+7, 6, k).
        \end{align*}
        None of the triplets satisfies these conditions.
        Therefore, we may assume that $P(\Delta(n-2k+1,k))> 43$. There are $21$ such pairs of $(n,k)$. Among these, $20$ pairs have $P(\Delta(n-k+1, k))\geq p_k$. 
        For these pairs, we apply Lemma \ref{k<7=>n divisor} to the prime divisors $p\geq p_k$ of $\Delta(n-k+1,k)$. As earlier, we have $v_p\leq 2$ for $p\geq 13$ and $v_{11}\leq 3$. That is, for $p\mid \Delta(n-k+1,k)$, we have
        \begin{align*}
            &\text{for}\ k\in\{5,6\}, \  p\geq 17,\quad p^2\mid \Delta(2u+2k-3,2,3),\quad \text{ for } k=4,\  p\geq 13, \quad p^2\mid \Delta(2u+7,2,2),\\
            &\text{for }k=3, \  p\geq 11,\quad p^2\mid \Delta(2u+5,2,2)\quad\text{ or } \quad p^3\mid \Delta(2u+5,4,3).
        \end{align*}
        For each of these triplets $(u,n,k)$, we factor $\Delta(2u+2n-2k+3,2,k)$. A direct computation shows that $P(\Delta(2u+2n-2k+3,2,k))\geq p_k$ for every such triplet. We then apply Lemma \ref{divisors of 2u+2i+1} to each prime divisor $p\geq p_k$ of this product. None of the triplets satisfies all the necessary divisibility conditions.
        The only remaining pair is $(n,k)=(50,3)$, for which $P(\Delta(48,3))=7<p_3=11.$ We consider this pair separately. We notice that as $P(\Delta(2u+2n-2k+3, 2,k))\geq 11=p_3$ for all $45<u\leq 1000$. Hence, we apply Lemma \ref{divisors of 2u+2i+1} and check that no values of $u$ satisfy the property.
        Hence the proof.
\end{proof}

\begin{lemma}\label{no factor k=2}
    Let $n\geq 2k$, $45<u\leq 1000$ and $\alpha=u+\frac{1}{2}$. Then $\nLnax$ has no factor of degree $k=2$.
\end{lemma}
\begin{proof}
        Let $\nLnax$ has a factor of degree $2$. By Lemma \ref{pmax1+2k}, we have $P(n(n-1))\leq 43$. Further, by Lemma \ref{k<7=>n divisor}, we have $\omega_7(n(n-1))\leq 1,$ and
        \[
        \nu_p(n(n-1))\leq
        \begin{cases}
        1, & 13\leq p\leq43,\\
        2, & p=7,11.
        \end{cases}
        \] 
        Using the bounds and the list of integers with $P(n(n-1))<100$ from \cite{najman_luca_x^2-1}, we find all values of $n$ satisfying these conditions. A computation gives $63$ such values of $n$. We divide these values into two cases.
    
    \noindent
        \textbf{Case 1:
        $P((n-2)(n-3))\leq43$}. By Lemma \ref{divisors of 2u+2i+1}(i), if a prime $p\geq 47$ divides $\Delta(2u+2n-1,2,2),$ then $p\mid(n-2)(n-3)$, which is impossible. Hence $P(\Delta(2u+2n-1,2,2))\leq 43.$ A computation for $46\leq u\leq 1000$ gives pairs $(u,n)$ satisfying this condition, to which we apply Lemma \ref{divisors of 2u+2i+1}(ii). 
        Since $u\leq1000$, we have $p^4>2u+2p+1$ for $p=7,11$ and $p^3>2u+2p+1$ for $p\geq 13$.
        Consequently, $v_p\leq 3$ for $p=7,11$ and $v_p\leq2$ for $p\geq 13$. 
        Consequently, for every prime $p\mid\Delta(2u+2n-1,2,2)$
        with $7\leq p\leq 43$, at least one of the following conditions must hold:
        \begin{align*}
        &p\mid(2u+3)(2u+5),\\
        &p^2\mid(2u+5)(2u+9),
        \end{align*}
        or, when $p=7,11$, $$p^3\mid(2u+7)(2u+13).$$
        
        There are only $16$ pairs $(u,n)$ satisfying these conditions. We now consider the prime divisors of $n(n-1)$. By Lemma \ref{k<7=>n divisor}, for $p\mid n(n-1)$, and $p\geq 7$, since $p$ cannot divide both $2u+7$ and $2u+9$ and as $v_p\leq 3$ for $p\in\{7, 11\}$, we have we have, $p^2\mid (2u+5)$ or $p^3\mid (2u+9)$. Similarly as $v_p\leq 2$ for $p\geq 13$, we have, $p^2\mid (2u+5)$. There are $3$ pairs satisfying this,
        $(u,n)\in\{(106, 16), (113, 9), (118, 4)\}.$ \\
      \noindent
    \textbf{Case 2: $P((n-2)(n-3))\geq 47$.}  
        For these $n$, we use Lemma \ref{k<7=>n divisor} to find corresponding $u$. For these values, we apply Lemma \ref{divisors of 2u+2i+1} as earlier. The only pair $(u,n)$ satisfying these conditions is $(u,n)=(511, 81)$.
    
        Combining both cases, we are left with $(u,n)\in\{(106, 16), (113, 9), (118, 4), (511, 81)\}.$ We now consider the Newton polygon of these polynomials. The following table gives suitable primes, the vertices of the corresponding Newton polygons, and the slopes of their right-most edges. 
        \begin{table}[H]
            \centering
            \begin{tabular}{|c|c|c|c|}
            \hline
             $(u,n)$ & $p$ & Vertices & $\phi^{(1)}$ \\
             \hline
               $(113,9)$  & $5$& $(0, 0), (5, 1), (9, 2)$ &${1}/{4}$\\
               \hline
               $(118,4)$ & $5$ & $(0, 0), (4, 1)$ &${1}/{4}$\\
               \hline
               $(511, 81)$ & $3$ &$(0, 0), (81, 40)$& ${40}/{81}$\\
               \hline
            \end{tabular}
        \end{table}
        For each of these three polynomials,
        the given prime satisfies the coefficient-divisibility hypotheses of Lemma \ref{fil1}. Since $\phi^{(1)}<\frac{1}{2}$ in every case, Lemma \ref{fil1} excludes a factor of degree $2$. Finally, consider $(u,n)=(106,16)$. We directly check the factorisation of $\nLnax$ for $(u,n)=(106, 16)$ and verify that it is irreducible. Therefore, $\nLnax$ has no factor of degree $2$, completing the proof.
\end{proof}

\section{Linear factor}
    For a positive integer $m$, recall, $$\mathcal{S}(m):=\{p:p \text{ is a prime and}  p\mid m\} \ \text{and then} \ \omega(m)=|\mathcal{S}(m)|.$$ 
We now state a result similar to \cite[Lemma 3]{banerjee}. 
\begin{lemma}\label{Prime dividing xi}
    Let $\xi\in\mathbb Z$ be a root of $\nLnax$. Then for every prime $p \mid \xi$ and for corresponding $\Np$,
    \(
    \phi^{(1)}\geq \nu_p(\xi)\geq 1.
    \)
\end{lemma}
\begin{proof}
        Let $p\mid\xi$. The Newton polygon $NP_p(x-\xi)$ consists of a single edge of slope \( \nu_p(\xi). \) Since $(x-\xi)$ is a factor of \( \mathcal{L}_n^{(\alpha)}(x)\),  Lemma \ref{dumas} implies that $\nu_p(\xi)$ is a slope of $\Np$. As $\phi^{(1)}$ is the largest slope of $\Np$, we obtain \( \phi^{(1)}\geq \nu_p(\xi) \geq 1 \) since $p \mid \xi.$ 
\end{proof}
    We now determine the primes $p$ that may belong to $\mathcal{S}(\xi)$ for given $u$ and $n$. We first consider the case $p=3$ and then examine the special case when $3\mid n(2u+2n+1)$.

\begin{lemma}\label{when 3|n(2u+2n+1)xi}
    Let $n\geq 2$, $45<u\leq 1000$ and $\alpha=u+\frac{1}{2}$. Suppose that $\nLnax$ has a linear factor $x-\xi$, where $\xi\in\mathbb Z$. 

    \begin{itemize}
   \item [(I)] If $3\mid n$, then one of the following holds:
    \begin{itemize}
            \item [(i)] $3^2\mid (2u+3)$ and $\nu_3(n)\leq \nu_3(2u+3)- 1$ or $3^4\mid (2u+9)$ and $\nu_3(n)\leq \nu_3(2u+9)-3$.
            \item [(ii)] $3^3\mid (2u+5)$ and $\nu_3(n)\leq \nu_3(2u+5)-2$ or $3^5\mid (2u+11)$ and $\nu_3(n)\leq \nu_3(2u+11)-4$.
            \item [(iii)] $3^3\mid (2u+7)$ and $\nu_3(n)\leq \nu_3(2u+7)-2$ or  $3^5\mid(2u+13)$ and $\nu_3(n)\leq \nu_3(2u+13)-4$.
               
    \end{itemize}
    \item [(II)] If $3\mid \xi(2u+2n+1)$, then one of the following holds:
    \begin{itemize}
        \item [(i)] $3\mid (2u+3)$.
        \item [(ii)] $3^2\mid (2u+5)$ or $3^4\mid (2u+11)$ or $3^6\mid (2u+17)$.
        \item [(iii)] $3^3\mid (2u+7)$ or $3^5\mid (2u+13)$.
    \end{itemize}
    \end{itemize}
\end{lemma}
\begin{proof}
        Let $3\mid n$. For $0\leq j<n$, if $3\nmid j$, then $3\mid\binom nj$. If $3\mid j$, then $n-j\geq3$, so $3\mid\Delta(2u+2j+3,2,n-j)$. Moreover, if $3\mid(2u+2n+1)$, then $3$ divides the product $\Delta(2u+2j+3,2,n-j)$ for every $j<n$. Thus, if $3\mid n$  or $3\mid(2u+2n+1)$, then every non-leading coefficient of $\nLnax$ is divisible by $3$, giving
        \[
        \nLnax\equiv(-1)^nx^n \pmod 3.
        \] 
        Thus, in either (I) or (II), we have $3\mid\xi$. Hence, by Lemma \ref{Prime dividing xi}, $\phi^{(1)}\geq\nu_3(\xi)\geq 1.$ We now analyse $\phi_j(3)$ directly to obtain the necessary conditions on $u$.
        By \eqref{x1j0}, we have $r_1\geq j_p$. If $r_1=j_p$, then $r_1\leq 3<12$. Otherwise, write $r_1=j_p+i_1$, where $i_1\geq 1$. Define $$v:=\nu_3(2u+2j_p+2i_p+1):=\max\{\nu_3(2u+2j_p+2i+1): 0\leq i\leq i_1\}.$$ Then from \eqref{phij}, as $\nu_3(\Delta(2u+3,2,r_1))=\nu_3(\Delta(2u+2j_p+1,2,i_1+1))$, and as $\phi^{(1)}\geq 1$, we have 
        \begin{align*}
            1\leq\phi^{(1)}=\phi_{r_1}(3)\leq \frac{\nu_3(\Delta(2u+2j_p+1,2, i_1+1))}{r_1}\leq \frac{v+\nu_3((i_1+1)!)}{r_1}\leq \frac{v}{r_1}+\frac{i_1+1-1}{2r_1}< \frac{v}{r_1}+\frac{1}{2}.
        \end{align*}
        Thus $\frac{v}{r_1}>\frac{1}{2}$ and $r_1<2v$.
        Further, since $3^v\leq 2u+2r_1+1$, we have $\frac{3^v-1-2u}{2}\leq r_1<2v$. Since $u\leq 1000$, this implies $v\leq 6$. Thus $r_1< 12$.
  
    \noindent
        (I). Let $3\mid n$. Since $u\leq1000$ and $j\leq11$, every term of $\Delta(2u+3,2,j)$ is at most $2u+23\leq2023<3^7$.
        Further, at most  $\lceil \frac{j}{3^h}\rceil$ terms of $\Delta(2u+3,2,j)$ are divisible by $3^h$. Therefore,
        \[
        \begin{aligned}
        \nu_3(\Delta(2u+3,2,j))
        &\leq\sum_{h=1}^{6}
        \left\lceil\frac{j}{3^h}\right\rceil\leq 
        \begin{cases}
        3+1+4=8,&7\leq j\leq9,\\
        4+2+4=10,&10\leq j\leq11.
        \end{cases}
        \end{aligned}
        \]
        Since $3\mid n$, it follows that $$ \nu_3\binom{n}{7},\ \nu_3\binom{n}{8}\geq 2, \qquad \nu_3\binom{n}{10},\ \nu_3\binom{n}{11}\geq 1.$$ These estimates hold whenever $j\leq n$. Consequently,$$\phi_j(3)=\frac{\nu_3(\Delta(2u+3,2,j)) -\nu_3\binom nj}{j}<1 \ \text{for}\ 7\leq j\leq \min\{11,n\}.$$
        Since $\phi^{(1)}=\phi_{r_1}(3)\geq 1$ and $r_1\leq 11$, we conclude that $r_1\leq 6.$ We consider $\phi_j(3)$ for $1\leq j\leq 6$.

        For $j<j_p$, we have $\phi_j(3)\leq 0$. Further, for $j_p<j<j_p+3$, we have $ \nu_3(\Delta(2u+3,2,j)) =\nu_3(2u+2j_p+1).$ Since $\nu_3\binom{n}{j} \geq \nu_3(n)-\nu_3(j)$ and $j-\nu_3(j)\geq j_p-\nu_3(j_p)$ for $j_p\in\{1,2,3\}$ and $j_p<j<j_p+3$, the condition $\phi_j(3)\geq 1$ implies
        \[
        \nu_3(2u+2j_p+1)
        \geq\nu_3(n)+j-\nu_3(j)
        \geq\nu_3(n)+j_p-\nu_3(j_p).
        \] 
        Also, since $3\mid n$ and $j_p\in\{1,2,3\}$, we have $ \nu_3\binom{n}{j_p}=\nu_3(n)-\nu_3(j_p).$ Consequently, $\phi_j(3)\geq 1$ implies $\phi_{j_p}(3)\geq 1$, which already yields the first alternative in the corresponding case of (I). Thus, it suffices to consider $j=j_p$ or $j_p+3\leq j\leq6$, with $j\leq n$. We now examine these possibilities for each value of $j_p$.

        \begin{itemize}
        \item[(a)] \textbf{$j_p = 1$}. We have $j \in \{1,4,5,6\}$.
        \[
        \phi_1(3) = \nu_3(2u+3) - \nu_3(n), \quad
        \phi_4(3) \le \frac{\nu_3(2u+3)+\nu_3(2u+9)-\nu_3(n)}{4},
        \]
        \[
        \phi_5(3) \le \frac{\nu_3(2u+3)+\nu_3(2u+9)-\nu_3(n)}{5}, \quad
        \phi_6(3) \le \frac{\nu_3(2u+3)+\nu_3(2u+9)-\nu_3(n)+1}{6}.
        \]
        Comparing these bounds, we get
        \[
        3^2 \mid (2u+3),\ \ \nu_3(n) \le \nu_3(2u+3)-1
        \quad\text{or}\quad 3^4 \mid (2u+9),\ \ \nu_3(n) \le \nu_3(2u+9)-3.
        \]
        
        \item[(b)] \textbf{$j_p = 2$}. We have $j \in \{2,5,6\}$:
        \[
        \phi_2(3) = \frac{\nu_3(2u+5)-\nu_3(n)}{2}, \quad
        \phi_5(3) \le \frac{\nu_3(2u+5)+\nu_3(2u+11)-\nu_3(n)}{5},\]
        \[\phi_6(3) \le \frac{\nu_3(2u+5)+\nu_3(2u+11)-\nu_3(n)+1}{6}.
        \]
        Notice here that if $3^2\mid (2u+5)$, then $\nu_3(2u+11)=1$. Therefore, we have,
        \[
        3^3 \mid (2u+5),\ \ \nu_3(n) \le \nu_3(2u+5)-2
        \quad\text{or}\quad 3^5 \mid (2u+11),\ \ \nu_3(n) \le \nu_3(2u+11)-4.
        \]
        
        \item[(c)] \textbf{$j_p = 3$}. Then $j \in \{3,6\}$:
        \[
        \phi_3(3) = \frac{\nu_3(2u+7)-\nu_3(n)+1}{3}, \quad
        \phi_6(3) \le \frac{\nu_3(2u+7)+\nu_3(2u+13)-\nu_3(n)+1}{6}.
        \]
        As earlier, if $3^2\mid (2u+7)$, then $\nu_3(2u+13)=1$. Therefore, this reduces to
        \[
        3^3 \mid (2u+7),\ \ \nu_3(n) \le \nu_3(2u+7)-2
        \quad\text{or}\quad 3^5 \mid (2u+13),\ \ \nu_3(n) \le \nu_3(2u+13)-4.
        \]
        \end{itemize}
    
        \noindent
        (II). Let $3\mid \xi(2u+2n+1)$.
        We have $j_p\leq r_1\leq 11$. Assume that $3\nmid (2u+3)$. Then we have $3\mid (2u+5)(2u+7)$.  Further, if $3\mid (2u+5)$ and $3^2\nmid (2u+5)$, then $\phi_j(p)<1$ for $1\leq j\leq 4$. Analysing $\phi_j(p)$ for $5\leq j\leq 7$, we get $\nu_3(2u+5)+\nu_3(2u+11)\geq 5$ implying $ \nu_3(2u+11)\geq 4.$
        Now, if $3^6\nmid (2u+11)(2u+17)$, then $\phi_8(p)<1$.
        Similarly, analysing $\phi_j(p)$ for $9\leq j\leq 11$, we get $\nu_3(2u+5)+\nu_3(2u+11)+\nu_3(2u+17)\geq 9$ or $\nu_3(2u+5)+\nu_3(2u+11)+\nu_3(2u+17)+\nu_3(2u+23)\geq 11$ which is impossible.
        If $3\mid (2u+7)$ and $3^3\nmid (2u+7)$, then $\phi_j(p)<1$ for $1\leq j\leq 5$. Considering $\phi_j(p)$ for $6\leq j\leq 8$, we get $\nu_3(2u+7)+\nu_3(2u+13)\geq 6$ implying $\nu_3(2u+13)\geq 5.$
        Finally, considering $\phi_j(p)$ for $9\leq j\leq 11$, we get $\nu_3(2u+7)+\nu_3(2u+13)+\nu_3(2u+19)\geq 9$ which is impossible since $u\leq 1000$.
\end{proof}

Now we find necessary conditions for a prime $p>3$ to divide $\xi$.
\begin{lemma}\label{prime divisors of xi}
    Let $45<u\leq 1000$, $\alpha=u+\frac{1}{2}$ and $n\geq 2$. Let $\xi\in\mathbb Z$ be a root of $\nLnax$. Then for any prime $p\geq 5$ dividing $\xi$, at least one of the following holds: 
    $$p\mid (2u+3)\quad\text{or}\quad p^2\mid (2u+5)\quad\text{or}\quad p^3\mid (2u+7) \quad\text{or}\quad p^4\mid (2u+9).$$
\end{lemma}
\begin{proof}
        Let $p\geq 5$ and $p\mid \xi$. Taking $k=1$ and $c_p=p-1$, we have $p\geq 1+ck$ and $2u+p^2<2000+p^2< (p-1)p^{p-1}$. Thus, \eqref{Main equation} is satisfied. Further, by Lemma \ref{Prime dividing xi}, $\phi^{(1)}=\phi_{r_1}(p)\geq 1$. Hence, by Lemma \ref{Main Lemma}, we have $r_1=j_p$. As $\phi_{r_1}(p)\leq \frac{v_p}{j_p}$, we have $\frac{v_p}{j_p}\geq 1$ and hence $j_p\leq v_p$. 
        As $p^5>2u+2p+1$ for all $p\geq 5$, we have $v_p\leq 4$ and hence $j_p\leq v_p\leq 4$. Thus, according as $j_p=1,2,3$ or $4$, we obtain
        \[
        p\mid(2u+3),\quad
        p^2\mid(2u+5),\quad
        p^3\mid(2u+7),\quad
        p^4\mid(2u+9),
        \]
        respectively.
\end{proof}

    Note that $2\nmid a_0$ and $\nu_2(a_j)=\nu_2\binom nj\geq0$ for $0\leq j\leq n$. Consequently, $\operatorname{NP}_2(\nLnax)$ consists of a single edge of slope $0$. Thus, the Newton polygon with respect to $2$ does not provide any restriction on $\nu_2(n)$.
   
\begin{lemma}\label{szego}
   Let $u,n\in\mathbb Z^+$ and $\alpha=u+\frac{1}{2}$. Any root $\xi$ of  $\mathcal {L}_n^{(\alpha)}(x)$ is positive and satisfies $$\xi\leq (4n+2u+3)+((4n+2u+3)^2-(2u+1)^2+1)^{\frac{1}2}\leq 2(4n+2u+3).$$ 
\end{lemma}
\begin{proof}
        By \cite[Theorem 6.31.3]{szego}, we have that the roots are all positive, and the largest root of $\Lnax$ satisfies \begin{align*}
        x_n&
        \leq\left(\frac{4n+2u+3}{2}+\left\{\frac{(4n+2u+3)^2+1-(2u+1)^2}{4}\right\}^\frac{1}{2}\right)\\
        &=\frac{1}{2}\left((4n+2u+3)+((4n+2u+3)^2-(2u+1)^2+1)^{\frac{1}2}\right).\end{align*}
        Then the root $\xi$ of $\nLnax$ satisfies $$\xi\leq 2x_n\leq (4n+2u+3)+((4n+2u+3)^2-(2u+1)^2+1)^{\frac{1}2}< 2(4n+2u+3).$$
\end{proof}

\noindent
\textbf{Proof of Proposition \ref{zero}:}

        We know that $\xi\mid \Delta(2u+3,2,n)$. Hence $\xi$ is odd. By Lemma \ref{choice of prime}, as $k=1$, $(2u+2n+1)\mid a_j$ for all $0\leq j\leq n-1$ and hence $\operatorname{Rad}(2u+2n+1)\mid\xi$. Similarly any odd prime $p\mid n$, $p\mid a_j$ for all $0\leq j\leq n-1$.
        Then $p\mid\xi$ and hence
        $\operatorname{Rad}\left(\frac{n}{2^{\nu_2(n)}}\right)\mid\xi$.
        
        Let $p$ be an odd prime dividing $n-1$. Let $r_p=\nu_p(n-1)$ and let $n-1=mp^{r_p}$. We claim that $p^{r_p}\mid a_j$ for all $0\leq j\leq n-2$. If $n-j\geq p^{r_p}$, then $p^{r_p}\mid\Delta(2u+2j+3, 2, n-j)$ and hence $p^{r_p}\mid a_j$. Thus, let $n-j<p^{r_p}$. As $n-1\geq p^{r_p}>n-j$, we have $j\geq 2$ in this case. then we  have $\binom{n}{j} = \frac{n(n - 1)}{j(j - 1)} \binom{n - 2}{j - 2}$. As $n - 1 = m p^{r_p}$, we have $n - 2 = m p^{r_p}-1=mp^{r_p}+\sum\limits_{i=0}^\infty(p-1)p^i$. Since $n-j<p^{r_p}$, the $p$-adic expansion of $n-j$ will be of the form $n-j=\sum\limits_{i=0}^{r_p-1}\ell_ip^{i}$, where $0\leq \ell_i\leq p-1$. For $i<r_p$, as the coefficients of the $p^i$ in the $p$-adic expansion of $n-2$ are all exactly $p-1$,  subtracting $n - j$ from $n - 2$ requires no borrows in base $p$. That is, $\sigma_p(j-2)=\sigma_p(n-2)-\sigma_p(n-j)$, where $\sigma_p(m)$ is the sum of the coefficients in the $p$-adic expansion of $m$. Thus by Lemma \ref{lucas-legendre}(ii), we have,
        \begin{align*}
        \nu_p\left(\binom{n-2}{j-2}\right)&=\nu_p((n-2)!)-\nu_p((j-2)!)-\nu_p((n-j)!)\\
        &=\frac{n-2-j+2-n+j-\sigma_p(n-2)+\sigma_p(j-2)+\sigma_p(n-j)}{p-1}=0.
        \end{align*}
        Therefore, $\nu_p\left(\binom{n}{j}\right)=\nu_p(n-1)-\nu_p(j)-\nu_p(j-1)$. Suppose $p^{s_p}\parallel (j-\delta)$, where $\delta\in\{0,1\}$. Then $\nu_p\left(\binom{n}{j}\right)=r_p-s_p$. Now consider $\nu_p(\Delta(2u+2j+3, 2, n-j))$. As $n-j<p^{r_p}$, we have $j>n-1+1-p^{r_p}=(m-1)p^{r_p}+1$ and hence $j-\delta> (m-1)p^{r_p}$. Also, as $j\leq n-2$, $j-\delta\leq mp^{r_p}-1$. That is, $(m-1)p^{r_p}< j-\delta<mp^{r_p}$, implying $p^{r_p}\nmid (j-\delta)$. Thus $s_p<r_p$. Hence $p^{s_p}\mid mp^{r_p}$ and as $n-1>j-\delta$, $mp^{r_p}-(j-\delta)\geq p^{s_p}$ implying $j-\delta\leq mp^{r_p}-p^{s_p}$. Therefore,
        we have $n-j=n-1+1-(j-\delta)-\delta\geq mp^{r_p}-mp^{r_p}+p^{s_p}+1-\delta\geq p^{s_p}$. Hence, $p^{s_p}\mid \Delta(2u+2j+3, 2, n-j)$ and we have $p^{r_p}\mid a_j$ for all $0\leq j\leq n-2$.
        That is, we have, $2u+2n-1\mid(\xi^n-n(2u+2n+1)\xi^{n-1})$ and $(n-1)\mid2^{\nu_2(n-1)}(\xi^n-n(2u+2n+1)\xi^{n-1})$. So we define:
        \begin{equation}
        \begin{aligned}\label{definition of d1d2}d_1=\gcd(n-1, 2^{\nu_2(n-1)}\xi^{n-1}),\ n_1=\frac{n-1}{d_1},\\ d_2=\gcd(2u+2n-1,\xi^{n-1}),\ \  \text{and}\  n_2=\frac{2u+2n-1}{d_2}.
        \end{aligned}
        \end{equation}
        Thus, we have
        \begin{equation}\label{Equivalence in proof}
        \begin{aligned}
           &\xi \equiv n(2u+2n+1) \equiv 2u+3 \pmod{n_1},\\
           &\xi \equiv n(2u+2n+1) \equiv 2n \pmod{n_2}\equiv -2u+1\pmod{n_2}.
        \end{aligned}
        \end{equation}
        Therefore,  $\xi = -2u+1+ k_2 n_2$ for some positive even integer $k_2$, and substituting into the first congruence, we have
        $$
           -2u+1 + k_2 n_2 \equiv 2u+3 \pmod{n_1}
            \implies 
           k_2 n_2 \equiv 2(2u+1) \pmod{n_1}.
        $$
        Let $n_0=\gcd(n_1,n_2)$. Clearly, $n_0\mid \gcd(n_1, 2u+1)$. Let $n_0n_3=\gcd(n_1, 2u+1)$. Then 
        \begin{align*}
            &k_2n_2\equiv 2(2u+1)\pmod{n_1}\implies k_2(2u+1)\equiv2(2u+1)d_2\pmod{n_1}\\
            &\implies k_2\equiv2d_2\pmod{\frac{n_1}{n_0n_3}}
            \implies k_2=2d_2+k_0\frac{n_1}{n_0n_3}.
        \end{align*}
        As $k_2$ is even and $n_1$ is odd, we have $k_0$ is even. Now,  $\xi=-2u+1+2n_2d_2+\frac{n_1n_2}{n_0n_3}k_0=4n+2u-1+\frac{n_1n_2}{n_0n_3}k_0$. Therefore,
        \begin{align}\label{xi-formula}\xi&=4n+2u-1+\frac{(n-1)(2u+2n-1)}{d_1d_2}\gamma,\end{align}
        where $\gamma=\frac{k_0}{n_0n_3}.$
        If $\gcd(n-1,2u+2n-1)=1$, then $n_0n_3=\gcd(n_1,2u+1)=\gcd(n_1,2u+2n-1)=1,$ since $n_1\mid(n-1)$. Hence $\gamma=k_0$. Further, as $\xi$ is odd and $n_2$ is odd, the identity $\xi=-2u+1+k_2n_2$ implies that $k_2$ is even. Since $ k_2=2d_2+k_0 n_1$ and $n_1$ is odd, $k_0$ is also even. Therefore, $\gamma\in 2\mathbb{Z}$ and $|\gamma|\geq 2$. By \eqref{xi-formula} and Lemma \ref{szego}, we obtain
        \begin{align*}
        \frac{2(n-1)(2u+2n-1)}{d_1d_2}
        &\leq|\xi-(4n+2u-1)|\leq|\xi|+(4n+2u-1)\\
        &<2(4n+2u+3)+(4n+2u-1)<6(2u+2n-1),
        \end{align*}
        since $u>1$. Consequently, $$d_1d_2>\frac{n-1}{3}.$$

\begin{lemma}\label{no factor n odd}
    Let $n\geq 2$ be an odd integer, $45<u\leq 1000$ and $\alpha=u+\frac{1}{2}$. Then $\nLnax$ has no linear factor.
\end{lemma}
\begin{proof}
        Assume that $\nLnax$ has a linear factor. By Theorem \ref{n=2, 3}, we can assume that $n\geq 5$. By Lemma \ref{k<7=>n divisor}, we have $\omega_5(n)\leq 1$ except when $u=611$ and $5\cdot 7\mid n$.
        Consider $u=611$ and $5\cdot7\mid n$. Since $3\parallel(2u+5)$, $3^2\parallel(2u+11)$ and $3\parallel(2u+17)$, Lemma \ref{when 3|n(2u+2n+1)xi} gives $3\nmid n(2u+2n+1)$. Further, by Lemma \ref{divisors of 2u+2i+1}, we have $\mathcal{S}(2u+2n+1)\subseteq\{5,7\}.$ However, since $5\cdot7\mid n$ and $5\nmid(2u+1)$, $7\nmid(2u+1)$, neither $5$ nor $7$ divides $2u+2n+1$. Consequently, $2u+2n+1=1$, a contradiction. Therefore, we can assume that $\omega_5(n)\leq 1$ and by Lemmas \ref{k<7=>n divisor} and \ref{when 3|n(2u+2n+1)xi}, we have $$n=3^ap^{b_p},$$ where $0\leq a\leq 5$, $5\leq p\leq 43$, $b_p \geq 1$ and $$b_p\leq\begin{cases}
        1&\text{if } p\geq 13,\\
        2&\text{if } 7\leq p\leq 11,\\
        3&\text{if }p=5.
        \end{cases}$$
        By Lemma \ref{k<7=>n divisor}, we have
        \begin{equation}\label{prime n odd condition}
        \begin{split}
        p^2\mid (2u+3)\ \text{if}\ 13\leq p\leq 43, \quad p^2\mid (2u+3)\ \text{or}\ p^3\mid (2u+5)\ \text{if}\ 7\leq p\leq 11, \\
        p^2\mid (2u+3)\ \text{or}\ p^3\mid (2u+5)\ \text{or}\ p^4\mid (2u+7)\ \text{if}\ p=5.
        \end{split}
        \end{equation}
        Corresponding to each prime $5\leq p\leq 43$, we find the values of $u$ satisfying \eqref{prime n odd condition}.
        For each pair $(u,p)$, we apply Lemma \ref{when 3|n(2u+2n+1)xi} to find the power of $3$ dividing $n$. 
        Further, by Lemma \ref{p>pk}, we know that $p$ satisfies \eqref{Main equation} and hence by Lemma \ref{Main Lemma 2}, $\nu_p(n)< v_p$. Combining all of these, we obtain a finite set of  $(u,n)$ by explicit calculation. Next, we consider $n=3^a$, $2\leq a\leq 5$, since $n=3$ is excluded by Theorem \ref{n=2, 3}. We use Lemma \ref{when 3|n(2u+2n+1)xi} to find a finite set of $u$ corresponding to each $n$.
         
        We now apply Lemma \ref{divisors of 2u+2i+1} to the pairs $(u,n)$ for which $P(2u+2n+1)\geq 47$. By Lemma \ref{divisors of 2u+2i+1}(i), if a prime $q\geq 47$ divides $2u+2n+1$, then $q\mid(2u+3)$. A direct computation shows that none of these pairs satisfies this necessary divisibility condition. Hence we consider the pairs of $(u,n)$ with $P(2u+2n+1)\leq 43$. By Lemma \ref{divisors of 2u+2i+1}, we have
        \begin{equation}\label{prime odd q condition}
        \begin{split}
        q\mid (2u+3)\ \text{if}\ q\geq 47\quad q\mid (2u+3)\ \text{or} \ q^2\mid (2u+5)\ \text{if}\ 13\leq q\leq 43, \\ q\mid (2u+3)\ \text{or} \ q^2\mid (2u+5)\ \text{or}\ q^3\mid (2u+7)\ \text{if}\ 7\leq q\leq 11,\\
        q\mid (2u+3)\ \text{or} \ q^2\mid (2u+5)\ \text{or}\ q^3\mid (2u+7)\ \text{or}\ q^4\mid (2u+9)\ \text{if}\ q=5.
        \end{split}
        \end{equation}
        A direct computation shows that the only pair $(u,n)$ satisfying \eqref{prime odd q condition} is $(301, 11)$.
        We verify directly that $\nLnax$ is irreducible for this case. This completes the proof.

\end{proof}
 
\begin{note}\label{Note for zero}
    For a fixed $(u,n)$, Lemmas \ref{prime divisors of xi} and \ref{when 3|n(2u+2n+1)xi} (II) provide a finite set $B$ of primes such that $\mathcal{S}(\xi)\subseteq B$. Since the prime divisors of $n-1$ and $2u+2n-1$ are known, we can determine the possible values of $d_1=\gcd(n-1, 2^{\nu_2(n-1)}\xi^{n-1})$ and $d_2=\gcd(2u+2n-1, \xi^{n-1})$ using $\mathcal{S}(\xi)\subseteq B$. Further, by Proposition \ref{zero},  $\operatorname{Rad}\left(\frac{n(2u+2n+1)}{2^{\nu_2(n)}}\right)\mid\xi.$ Combining this divisibility condition with $\mathcal{S}(\xi)\subseteq B$ and the upper bound for $\xi$ from Lemma \ref{szego}, we obtain a finite set of possible integer roots $\xi$. Finally, the congruences in \eqref{Equivalence in proof} allow us to reduce this set further.

\end{note}

\begin{corollary}\label{corollary for d2=1}
    Let $n\geq 2$ be an even integer, $45<u\leq 1000$ and $\alpha=u+\frac{1}{2}$. Assume that $\nLnax$ has an integer root $\xi$ and assume that $\gcd(n-1, 2u+2n-1)=1$. If $\gcd(\xi, 2u+2n-1)=1$, then $\xi=4n+2u-1$  and $P(n)< 5$.
\end{corollary}
\begin{proof}
        Suppose $\xi$ and $2u+2n-1$ are relatively prime. Then $d_2=1$ in \eqref{definition of d1d2}. Assume that $\xi\neq 4n+2u-1$. Then $\gamma\neq 0$  in Proposition \ref{zero} and as $\gcd(n-1, 2u+2n-1)=1$, $d_1>
        \frac{n-1}{3}$. If $n$ is even, then $n-1$ is odd. As $d_1$ is a divisor of $n-1$, $d_1=n-1$. If $\gamma\leq -2$, then by Proposition \ref{zero}, we have $\xi\leq 4n+2u-1-2(2u+2n-1)<0$, contradicting Lemma \ref{szego}. Therefore, $\gamma\geq 2$, and hence $\xi\geq 4n+2u-1+2(2u+2n-1)> 2(4n+2u+3)$, since $u >45$. This contradicts Lemma \ref{szego}. Therefore, $\gamma=0$ and hence $\xi=4n+2u-1$. 
    
        Now, assume that there exists a prime $p\geq 5$ dividing $n$. By Proposition \ref{zero}, $p\mid \xi$ and hence $p\mid (2u-1)$. On the other hand, Lemma \ref{k<7=>n divisor} with $k=1$, implies $p \mid (2u+3)(2u+5)(2u+7)$. Consequently, $p$ divides at least one of $4,6,8$, which is impossible for $p\geq 5$. Therefore, $P(n)<5$.
\end{proof}
    The argument of Banerjee \cite{banerjee} relies on the quantities $\phi_j(p)$ for primes $p \mid d_1$ and, crucially, shows that $\nu_p(n-1)$ cannot be large. In contrast, if $p \mid (2u+3)$, we have no control over the size of $\nu_p(n-1)$. Therefore, the same line of reasoning does not apply in our case.
    Next, we state a computational lemma.
    \begin{lemma}\label{Computational lemma for n=2^a}
    For $95\leq T\leq 2003$, odd integer and $a\geq 3$, the equation
    $\prod\limits_{\substack{p\mid T,\\ p\ \text{prime}, \ s_p\geq 0}}p^{s_p}-2^a=T-2$
    has a solution if and only if $(\frac{T-3}{2},2^{a-1})\in \mathcal{T}$, where $\mathcal{T}$ is defined as, 
        {\small\begin{align*}
        \mathcal{T}&=\{(117,4), (360,4),(163,8),
        (46,16), (51,16), (96,16), (105,16), (171,16),
        (186,16),(296,16),(321,16),\\
        &(348,16), (546,16),(591,16), (921, 16), (996,16),
        (448,32),(57,64),(107,64), (156,64),(219,64), (300,64),\\
        &(450,64), (597,64),(786,64),
        (56,256),
        (81,256), (108,256),(126,256), (177,256), (306,256),(351,256), \\
        &(381,256), (432,256),(466,256),
        (681,256), (756,256),(806,256),(837,256),(891,256),(688,512),
        (69,1024),\\
        &(231,1024), (312,1024),(417,1024), (510,1024), (609,1024),(851,1024),(972,1024), (156,4096),(191,4096),\\
        &(291,4096), (534,4096),(591,4096),(642,4096), (681,4096),
        (966,4096),(789,65536),(765,262144)\}.
    \end{align*}}
    \end{lemma}
    \begin{proof}
        As $T\leq 2003$ and $T$ is odd, we have $\omega(T)\leq 4$. Consider the equation $\prod\limits_{\substack{p\mid T,\\ p\ \text{prime}, s_p\geq 0}}p^{s_p}-2^a=T-2$. For a fixed $T$, we have finitely many $p\mid T$, we write $$\prod\limits_{i=1}^{\omega(T)}p_i^{s_i}-2^a=T-2,$$ where $p_i\mid T$.
        We solve these equations by transforming it into Thue equations of the form $$\left(\prod\limits_{i=1}^{\omega(T)}p_i^{\tilde{s_i}}\right)X^3-2^{a_0}Y^3=T-2,\quad X=\prod\limits_{i=1}^{\omega(T)}p_i^{{S_i}},\ Y=2^A,$$ $$s_i=3S_i+\tilde{s_i},\  a=3A+a_0,\ 0\leq \tilde{s_i}, a_0\leq 2,\ a\geq 3, \ s_i\geq 0.$$ 
        Let $M=\prod\limits_{i=1}^{\omega(T)}p_i^{\tilde{s_i}}$. There are a total of $3^{\omega(T)+1}$ equations corresponding to each $T$ in the given range.
        To reduce computational effort, we first apply sieves to eliminate tuples $(M, a_0, T)$ for which the corresponding Thue equation has no admissible solutions.
        Let $p \mid T$ be a prime factor. If $p \mid M$, then $2^{a-1} \equiv 1 \pmod p$. Consequently, the multiplicative order $\text{ord}_{p}(2)$ must divide $a - 1$.  If $3 \mid \text{ord}_p(2)$, then $a_0 = 1$. Thus, if $a_0 \in \{0, 2\}$, for any prime factor $p \mid T$ satisfying $3 \mid \text{ord}_p(2)$, we have $p \nmid M$.
        
        We choose a set of integers $q$ such that the number of cubes modulo $q$ is small. In particular, we choose powers of $3$ and primes $q \equiv 1 \pmod 3$. For these elements, the subgroup of non-zero cubic residues in $\mathbb{Z}/q\mathbb{Z}$ has index at least $3$, and hence the number of non-zero cubes will be at most $\frac{q}{3}$. We choose $$\mathcal{M} = \{7, 9, 13, 19, 27, 31, 37, 43, 61\}.$$
        A tuple $(M, a_0, T)$ is discarded if for any $q \in \mathcal{M}$, the congruence $$M x^3 - 2^{a_0} y^3 \equiv T-2 \pmod q$$ has no solutions $x \in \mathcal{C}_X(q)$ and $y \in \mathcal{C}_Y(q)$, where: $\mathcal{C}_X(q) = \{ \prod p_i^{e_i} \pmod q , \text{ where } p_i \mid T, e_i\geq 0 \}$  and $\mathcal{C}_Y(q) = \{ 2^{A} \pmod q \mid A \in \mathbb{Z}^+ \}$.
         
        Since $Y = 2^A$ with $A \ge 1$, we have $Y^3 = 2^{3A} \equiv 0 \pmod 8$. Modulo 8, we have $$M X^3 \equiv T-2 \pmod 8 \implies X^3 \equiv M^{-1} (T-2) \pmod 8$$ as $M$ is an odd integer. As $X$ is an odd integer  $X^3 \equiv X \pmod 8$. Hence we have $$X \equiv M^{-1} (T-2)\pmod 8.$$ As $X = \prod p_i^{e_i}$, $e_i\geq 0$ is formed exclusively from prime factors of $T$, $X \pmod 8$ must be an element of the multiplicative subgroup $H_T \subseteq (\mathbb{Z}/8\mathbb{Z})^\times$ generated by $\{p_i \bmod 8 : p_i \mid T\}$. We discard the equation if $M^{-1} (T-2) \pmod 8 \notin \langle p_i \bmod 8 : p_i \mid T \rangle$.
        For each remaining tuple $(M,a_0,T)$, we solve the Thue equation $$ MX^3-2^{a_0}Y^3=T-2 $$ over the integers using SageMath. We retain only the solutions satisfying $$X=\prod_{i=1}^{\omega(T)}p_i^{S_i},\quad S_i\geq 0,\qquad Y=2^A,\quad A\geq 1.$$ The computation yields precisely the $59$ pairs listed in $\mathcal{T}$. Conversely, direct substitution verifies that each pair in $\mathcal{T}$ satisfies the original equation. This completes the proof.

    \end{proof}
    
    \begin{lemma}\label{n=2^a}
        Let $2n=2^a$, $a\geq 2$. Let $45<u\leq 1000$ and $\alpha=u+\frac{1}{2}$. Then $\nLnax$ has no linear factor.
    \end{lemma}
    \begin{proof}
        Let $2n=2^a$. If $a=2$, then $n=2$ and by Theorem \ref{n=2, 3}, $\mathcal{L}_2^{(\alpha)}(x)$ is irreducible for all $\alpha=u+\frac{1}{2}$. Hence, we assume that $a\geq 3$.
        We first show that every prime $p$ dividing $(2u+2n+1)$, also divides $(2u+3)$. Suppose that there exists a prime $p\geq 5$ such that $$p\mid (2u+2n+1) \quad \text{and}  \quad p\nmid (2u+3).$$ Then by Lemma \ref{divisors of 2u+2i+1}, $p\leq 43$ and
        \begin{equation}\label{prime condition}
        \begin{split}
        &p^2\mid (2u+5),\  \text{if} \ p\geq 13,\quad p^2\mid (2u+5) \text{ or } p^3\mid (2u+7),\  \text{if} \ 7\leq p\leq 11,\\
        &p^2\mid (2u+5) \text{ or } p^3\mid (2u+7) \text{ or } p^4\mid (2u+9)\  \text{if} \ p=5.
        \end{split}
        \end{equation}
        For each prime $5\leq p\leq 43$, we define $E_p$ to be the set of all values $u$ such that $45<u\leq 1000$ and $u$ satisfies \eqref{prime condition}. Let $E=\bigcup\limits_{5\leq p\leq 43}E_p$. For each $u$ in $E$, we use Lemmas \ref{divisors of 2u+2i+1} and \ref{when 3|n(2u+2n+1)xi} to determine a set $\mathcal{B}:=\mathcal{B}_{u}$ containing all possible prime divisors of $2u+2n+1$. Clearly, $p\in\mathcal{B}$. We notice that for all $u\in E$, $2\leq |\mathcal{B}|\leq 4$. Let  $p_i\in\mathcal{B}$ and $p_1=p$. Thus, we formulate equations of the form $\prod\limits_{i=1}^{|\mathcal{B}|}p_i^{b_i}-2^{a}=2u+1$, where $b_i\geq 0$, $b_1\geq 1$ and  $a \geq 3$. The solutions for this equation can be found by transforming it into Thue equations of the form {$$\prod\limits_{i=1}^{|\mathcal{B}|}p_i^{\tilde{b_i}}X^3-2^{a_0}Y^3=2u+1,\quad X=\prod\limits_{i=1}^{|\mathcal{B}|}p_i^{B_i},\ Y=2^A,$$
        $$ b_i=\tilde{b_i}+3B_i,\ \  a=a_0+3A,\quad 0\leq \tilde{b_i}, a_0\leq 2,\ a\geq 3,\ b_i\geq 0,\ b_1\geq 1 .$$}   
        The only solutions of these equations correspond to the following pairs $(u,n)$:
        $$(u,n)\in\{(308,4), (933,4), (71,16), (267, 16),  (184,128),(316, 128), (434,128), (169,1024)\}.$$ We directly calculate the factorisation of these $\nLnax$ and conclude that they are irreducible. Therefore, we can assume that if $$p>3\quad \text{and}\quad p\mid (2u+2n+1),\quad \text{then} \quad p\mid (2u+3).$$ Now, suppose that $3\mid (2u+2n+1)$ and $3\nmid (2u+3)$. Since $n$ is a power of $2$, we have $3\nmid n$, and hence $3\nmid (2u+1)$. Therefore, $3\mid (2u+5)$. By Lemma \ref{when 3|n(2u+2n+1)xi}, we obtain $3^2\mid (2u+5)$ or $3^4\mid (2u+11)$ or $3^6\mid (2u+17)$.  Further, since $3\nmid(2u+3)$ and $95\leq2u+3\leq2003$, we have $1\leq\omega(2u+3)\leq 3.$
        For $p_i\in\mathcal{B} $, where $1\leq i\leq \omega(2u+3)$, we formulate the equations $3^{b}\prod\limits_{i=1}^{\omega(2u+3)}p_i^{c_i}-2^a=2u+1$, where $c_i\geq 0$, $b \geq 1$, $a\geq 3$. As in the earlier case, we transform these into Thue equations of the form:
        $$3^{b_0}\prod\limits_{i=1}^{\omega(2u+3)}{p_i^{\tilde{c_i}}}X^3-2^{a_0}Y^3=2u+1, \quad X=3^B\prod\limits_{i=1}^{\omega(2u+3)}{p_i^{C_i}},\ Y=2^A,$$
        $$c_i=\tilde{c_i}+3C_i, b=b_0+3B,\  a=a_0+3A,\ \ 0\leq \tilde{c_i}, b_0,a_0\leq 2,\ c_i\geq 0,\ b\geq 1,\ a\geq 3.$$
    
        \noindent The only equations with a solution are those corresponding to  
        $$(u,n)\in\{ (65, 8), (356,8), (506, 8),  (236, 128), (443, 128), (965, 128), (254, 512)\}.$$
        We directly calculate the factorisation of these polynomials and verify that they are irreducible. 
        Hence, we can conclude that $p\mid (2u+2n+1)$ implies that $p\mid (2u+3)$. Thus by Lemma \ref{Computational lemma for n=2^a} with $T=2u+3$, we get that $(u,n)\in\mathcal{T}$. For $n\leq 1024$, we directly check the factorisation of $\nLnax$ and verify that they are irreducible. We consider the remaining pairs. For each $u$, we use Lemmas \ref{prime divisors of xi} and \ref{when 3|n(2u+2n+1)xi}(II) to determine a set $\mathcal{C}:=\mathcal{C}_u$ containing all possible prime divisors of $\xi$. Thus, $\mathcal{S}(\xi) \subseteq\mathcal{C}$. 
        Now, we list all the pairs $(u,n)\in\mathcal{T}$ with $n>1024$ and   $\gcd(n-1, 2u+2n-1)=1$. 
    
        \begin{center}
        \scalebox{0.7}{\begin{tabular}{|c|c|c|c|c|c|}
        \hline
        $(u,n)$ &  $\mathcal{C}$ & $2u+2n-1$ &   $4n+2u-1$\\
        \hline
        $(156, 4096)$& $\{3,5,7\}$& $11\cdot 773$ &$3^2 \cdot 5 \cdot 7 \cdot 53$\\
        $(191,4096)$ & $\{3,5,7,11\}$ & 
        $8573$  & $5 \cdot 7 \cdot 479$\\
        
        $(291,4096)$ & $\{3,5,13\}$ &
        $31\cdot283$ &
         $3^2 \cdot 5 \cdot 13 \cdot 29$ \\
        
        $(534,4096)$ & $\{3,7,17\}$& 
        $47\cdot197$ &
         $3^2 \cdot 7 \cdot 277$ \\
         $(681, 4096)$& $\{3,5,7, 13\}$ & $41 \cdot 233$& $3 \cdot 5 \cdot 7 \cdot 13^2$\\
        $(966,4096)$ & $\{3,5,43\}$ & 
        $53\cdot191$ &
        $3^2 \cdot 5 \cdot 11 \cdot 37$ \\
        $(789, 65536)$& $\{3, 17, 31\}$ & $11 \cdot 31 \cdot 389$ & $3 \cdot 17 \cdot 5171$\\
        $(765, 262144)$ &$\{3,7, 73\}$ & $525817$ & $3 \cdot 5 \cdot 7 \cdot 73 \cdot137$\\
        \hline
        \end{tabular}}
        \end{center}
        We see that for all of these pairs, $\gcd(\xi, 2u+2n-1)=1$ from the set $\mathcal{C}$. So by Corollary \ref{corollary for d2=1}, as $n$ is even, $\xi=4n+2u-1$. But for all of these cases except $(u,n)=(681, 4096)$, we see that there is at least one prime $p\mid 4n+2u-1$ and $p\notin\mathcal{C}$. Therefore, $\nLnax$ is irreducible for all these cases.  Let $(u,n)=(681, 4096)$. We have $\xi=4n+2u-1=17745$. But we see that $\mathcal{L}_n^{(\alpha)}(17745)\equiv 6 \pmod{11}$ and hence $\mathcal{L}_n^{(\alpha)}(17745)\neq 0$.
        Therefore, we are left with the cases
        $(u,n)\in \{(591,4096),(642,4096)\}$

        Let $(u,n)=(591, 4096)$. Then $\gcd(n-1, 2u+2n-1)=91$. Since $\mathcal{C}=\{3,5,79\}$ and $2u+2n-1=7\cdot13\cdot103$, we have
        $\gcd(\xi,2u+2n-1)=1$. Hence, by \eqref{definition of d1d2}, $d_2=1$. By Lemma \ref{szego}, $\xi\leq (4n+2u+3)+((4n+2u+3)^2-(2u+1)^2+1)^{\frac{1}{2}}\leq 35098$. Now, from \eqref{Equivalence in proof}, we have, $\xi\equiv -2u+1\pmod{n_2}$. As $d_2=1$, $n_2=2u+2n-1$ and $\xi\equiv -1181\pmod{9373}$. The only odd number in the interval $[0, 35098]$ satisfying this equation is  $\xi=17565=3\cdot 5\cdot 1171$, which is a contradiction as $1171\notin\mathcal{C}$.
    
        Let $(u,n)=(642, 4096)$. As earlier,  by Lemma \ref{szego}, $\xi\leq  35295,$ $\mathcal{C}=\{3, 11, 13\}$ and $2u+2n-1=5^2\cdot 379$, implying $d_2=1$. Therefore, by \eqref{Equivalence in proof}, $\xi\equiv -2u+1\pmod{2u+2n-1}$. That is, $\xi\equiv -1283\pmod{9475}$ and the only odd integer in the interval $[0, 35295]$ is $\xi=17667=3^2\cdot 13\cdot 151$, which is a contradiction as $151\notin\mathcal{C}$.
        Hence the proof.
    \end{proof}

    \begin{lemma}\label{P(n)>3}
        Let $n\geq 2$, $45<u\leq 1000$ and $\alpha=u+\frac{1}{2}$. If $\nLnax$ has a linear factor, then $P(n)=3$.
    \end{lemma}
    \begin{proof}
        By Lemma \ref{n=2^a}, we have $P(n)\geq 3$ and by Lemma \ref{no factor n odd}, $n$ is even. Suppose $P(n)>3$. By Lemma \ref{k<7=>n divisor}, we know that $\omega_5(n)=1$ except for the case $u=611$ and $5\cdot 7\mid n$, in which case $\omega_5(n)=2$.
        Let $u=611$ and $5\cdot 7\mid n$. By Lemma \ref{when 3|n(2u+2n+1)xi}, as $3\mid (2u+5)$ and $3^2\nmid (2u+5)$, $3^5\nmid (2u+11)$, we have $3\nmid (2u+2n+1)$. Further by Lemma \ref{divisors of 2u+2i+1}, we have $\mathcal{S}(2u+2n+1)\subseteq\{5, 7\}$. But as neither $5$ nor $7$ divides $2u+1$ and as we assumed $5\cdot 7\mid n$, we have $2u+2n+1=1$, which is a contradiction.
        Therefore, we assume $\omega_5(n)=1$ and  $2n=2^a3^bq^c$, $q\leq 43$, $a\geq 2$ $b\leq 5$ and \begin{align}\label{c limit equation}c\leq\begin{cases}
           1&\text{if } q\geq 13,\\
           2&\text{if } 7\leq q\leq 11,\\
           3&\text{if } q=5.
        \end{cases}
        \end{align}
        Also, $b\geq 1$ only if the conditions in Lemma \ref{when 3|n(2u+2n+1)xi} are satisfied. 
        For $q\mid n$, by Lemma \ref{k<7=>n divisor}, we have \begin{align}\label{prime q condition}
        &q^2\mid (2u+3)\ \text{if}\ 13\leq q\leq 43, \quad q^2\mid (2u+3)\ \text{or}\ q^3\mid (2u+5)\ \text{if}\ 7\leq q\leq 11, \\
        &q^2\mid (2u+3)\ \text{or}\ q^3\mid (2u+5)\ \text{or}\ q^4\mid (2u+7)\ \text{if}\ q=5.
        \end{align}
        We construct a set $E_q$ of pairs $(u,q)$ for each $5\leq q\leq 43$, where $u$ satisfies \eqref{prime q condition}. Define $\tilde{E}=\bigcup\limits_{5\leq q\leq 43}E_q$. For each of $(u,q)\in\tilde{E}$, by using Lemmas \ref{prime divisors of xi} and \ref{when 3|n(2u+2n+1)xi}, we define a set $\mathcal{D}:=\mathcal{D}_{(u,q)}$ such that $\mathcal{S}(\xi)\subseteq\mathcal{D}$. By Proposition \ref{zero}, as $\operatorname{Rad}(2u+2n+1)\mid \xi$, we have $\mathcal{S}(2u+2n+1)\subseteq\mathcal{S}(\xi)\subseteq\mathcal{D}$. Note that $q\nmid (2u+1)$ as $q\mid (2u+3)(2u+5)(2u+7)$ and $q\geq 5$ and hence $q\nmid (2u+2n+1)$. We see that for $7$ values of $(u,q)$, $\mathcal{D}=\{q\}$, which implies $2u+2n+1=1$. Therefore, we consider the rest of the pairs $(u,q)$ and see that $2\leq |\mathcal{D}|\leq 4$. First, we assume that $3\nmid n$. Therefore, for $q_i\in\mathcal{D}$, we have equations of the form $\prod\limits_{i=1}^{|\mathcal{D}|-1}q_i^{d_i}-2^aq^c=2u+1$, where  $a\geq 2$, $d_i\geq 0$, $q_i\neq q$ and $c$ is according to \eqref{c limit equation}. As earlier, we construct the Thue equations:
        $$\prod\limits_{i=1}^{|\mathcal{D}|-1}q_i^{\tilde{d_i}}X^3-2^{a_0}q^{c_0}Y^3=2u+1,\quad X=\prod\limits_{i=1}^{|\mathcal{D}|-1}q_i^{D_i},\ Y=2^Aq^C,$$ $$d_i=\tilde{d_i}+3D_i,\ a=a_0+3A, c=c_0+3C, \ 0\leq\tilde{d_i}, a_0, c_0\leq 2,\  a\geq2,\  c\geq 1\text{ and satisfies \eqref{c limit equation}, }\ d_i\geq 0.$$
        The only equations with a solution among these correspond to $(u,n)\in\{(111, 10), (236, 20),(486, 40), (561, 100),\\ (366, 196), (261, 400), (60, 1600)\}$.

        Next, assume that $3\mid n$. As $\operatorname{Rad}\left(\frac{n}{2^{\nu_2(n)}}\right)\mid \xi$ by Proposition \ref{zero}, $3\in \mathcal{D}$. We have $3\mid (2u+2n+1)$ if only if $3\mid (2u+1)$. So, first assume that $3\nmid (2u+1)$ and hence $3\nmid (2u+2n+1)$. We omit the pairs with $\mathcal{D}=\{3, q\}$ as that would imply $2u+2n+1=1$. Then we have equations of the form $\prod\limits_{i=1}^{|\mathcal{D}|-2}q_i^{d_i}-2^a3^bq^c=2u+1$, where $d_i\geq 0$, $q_i\neq q, q_i\neq 3$, $b\leq 5$ and $c$ is according to \eqref{c limit equation}. As earlier, we construct the Thue equations: $$\prod\limits_{i=1}^{|\mathcal{D}|-2}q_i^{\tilde{d_i}}X^3-2^{a_0}3^{b_0}q^{c_0}Y^3=2u+1,\quad X=\prod\limits_{i=1}^{|\mathcal{D}|-2}q_i^{D_i},\ Y=2^A3^Bq^C,$$ $$d_i=\tilde{d_i}+3D_i,\ a=a_0+3A, b=b_0+3B,\  c=c_0+3C, \ 0\leq\tilde{d_i}, a_0, b_0, c_0\leq 2,$$
        $$ a\geq 2,\ 1\leq b\leq 5,\  c\geq 1\text{ and satisfies \eqref{c limit equation}, }\ d_i\geq 0 .$$
        None of these equations has a solution. 
        Therefore, we finally assume that $3\mid n$ and $3\mid (2u+2n+1)$. Then we have equations of the form $\prod\limits_{i=1}^{|\mathcal{D}|-1}q_i^{d_i}-2^a3^bq^c=2u+1$, where $d_i\geq 0$, $q_1=3,$ $q_i\neq q$, $d_1\geq 1$, $b\leq 5$ and $c$ is according to \eqref{c limit equation}. As earlier, we construct the Thue equations:
        $$\prod\limits_{i=1}^{|\mathcal{D}|-1}q_i^{\tilde{d_i}}X^3-2^{a_0}3^{b_0}q^{c_0}Y^3=2u+1,\quad X=\prod\limits_{i=1}^{|\mathcal{D}|-1}q_i^{D_i},\ Y=2^A3^Bq^C,$$ $$d_i=\tilde{d_i}+3D_i,\ a=a_0+3A, b=b_0+3B,\  c=c_0+3C,$$ 
        $$ 0\leq\tilde{d_i}, a_0, b_0, c_0\leq 2\ a\geq 2,\ 1\leq b\leq 5,\ c\geq 1\text{ and satisfies \eqref{c limit equation}},\ d_i\geq 0,\ d_1\geq 1 .$$
        The only equations with a solution correspond to $(u,n)\in\{(361, 30), (361, 900)\}$.
        Combining the three cases, we have $(u,n) \in \{(111, 10),   (236, 20), (361, 30), (486, 40), (561, 100), (366,196), (261, 400), (361, 900),(60, 1600)\}$.
        Further, by Lemmas \ref{Main Lemma 2}(i) and \ref{p>pk}, we have $u_q+1\leq v_q$ for all $q\mid n$. Hence we can remove $(u,n)\in\{(366,196)(261,400),(361, 900)\}$ and we are left with $$(u,n)\in\{(111, 10), (236, 20), (361, 30), (486, 40), (561, 100), (60, 1600)\}.$$ 
        We notice that for all these cases, $\gcd(n-1,2u+2n-1)=1$. So we find $\mathcal{D}$ corresponding to each of these pair $(u,n)$.
        \begin{center}
        \scalebox{0.8}{
        \begin{tabular}{|c|c|c|}
        \hline
        $(u, n)$ & $\mathcal{D}$ & Factorisation of $2u + 2n - 1$ \\
        \hline
        $(111, 10)$ & $\{3, 5\}$ & $241$ \\
        $(236, 20)$ & $\{3, 5, 19\}$ & $7 \cdot 73$ \\
        $(361, 30)$ & $\{3, 5, 29\}$ & $11 \cdot 71$ \\
        $(486, 40)$ & $\{3, 5, 13\}$ & $1051$ \\
        $(561, 100)$ & $\{3, 5, 7\}$ & $1321$ \\
        $(60, 1600)$ & $\{3, 5, 41\}$ & $3319$ \\
        \hline
        \end{tabular}}
        \end{center}
       For each of these pairs, we have $\gcd(n-1,2u+2n-1)=1$. Further, since $\mathcal{S}(2u+2n-1)\cap\mathcal{D}=\phi$ and $\mathcal{S}(\xi)\subseteq\mathcal{D}$,
we obtain $\gcd(\xi,2u+2n-1)=1$.  Thus, by Corollary \ref{corollary for d2=1}, as $n$ is even, $P(n)<5$, contradicting $5\mid n$ in every case.
        Thus, we proved that $P(n)=3$. 
        
    \end{proof}
    
    \noindent
\textbf{Proof of Theorem \ref{Main Theorem}:}

    By Lemmas \ref{nofactor7}, \ref{no factor 3-6}, \ref{no factor k=2}, \ref{no factor n odd}, \ref{n=2^a} and \ref{P(n)>3}, the only case remaining now is when $k=1$ and  $2n=2^a3^b$, $a\geq 2$, $0<b\leq 5$.
    We see that when $2u+3=3^6$, there are no primes $q$ dividing $2u+2n+1$ by Lemma \ref{divisors of 2u+2i+1}, which is a contradiction. So, we assume that $2u+3\neq 3^6$.
    Assume that $b=5$. Then by Lemma \ref{when 3|n(2u+2n+1)xi}, $3^6\mid (2u+3)$. As we assumed $2u+3\neq 3^6$, then $b< 5$. 
    Hence we have, by Lemma \ref{when 3|n(2u+2n+1)xi} (I),
    \begin{equation}\label{b equation}
    \begin{aligned}
    &\text{if } b=4,\text{ then}
    \quad 3^5\mid (2u+3)\ \text{or } 3^6\mid (2u+5)
       \ \text{or } 3^6\mid (2u+7),\\[2pt]
    &\text{if } b=3,\text{ then}\quad 3^4\mid (2u+3)\ \text{or } 3^6\mid (2u+9)
       \ \text{or } 3^5\mid (2u+5)\ \text{or } 3^5\mid (2u+7),\\[2pt]
    &\text{if } b=2,\text{ then} \quad 3^3\mid (2u+3)\ \text{or } 3^5\mid (2u+9)
       \ \text{or } 3^4\mid (2u+5)\ \text{or } 3^6\mid (2u+11)\\
       &\quad \text{or } 3^4\mid (2u+7)
       \ \text{or } 3^6\mid (2u+13),\\[2pt]
    &\text{if } b=1,\text{ then}\quad 3^2\mid (2u+3)\ \text{or } 3^4\mid (2u+9)
       \ \text{or } 3^3\mid (2u+5)\ \text{or } 3^5\mid (2u+11)\\
    &\quad
        \text{or } 3^3\mid (2u+7)
       \ \text{or } 3^5\mid (2u+13).
    \end{aligned}
    \end{equation}
    \noindent
    For each of $u$, by using Lemmas \ref{prime divisors of xi} and \ref{when 3|n(2u+2n+1)xi} (II), we define a set $\mathcal{E}:=\mathcal{E}_{}$ such that $\mathcal{S}(\xi)\subseteq\mathcal{E}$. By Proposition \ref{zero}, as $\operatorname{Rad}(2u+2n+1)\mid \xi$, $\mathcal{S}(2u+2n+1)\subseteq\mathcal{S}(\xi)\subseteq\mathcal{E}$. Then we have $1\leq |\mathcal{E}|\leq 4$ and for each $q_i\in\mathcal{E}$, $1\leq i\leq |\mathcal{E}|$, we have equations of the form $\prod\limits_{i=1}^{|\mathcal{E}|}q_i^{c_i}-2^a3^b=2u+1$, with $c_i\geq 0$ and $q_i=3$ for some $i$ if and only if $3\mid (2u+1)$ and $b$ is according to \eqref{b equation}. Correspondingly, we have Thue equations of the form
    $$\prod\limits_{i=1}^{|\mathcal{E}|}q_i^{\tilde{c_i}}X^3-2^{a_0}3^{b_0}Y^3=2u+1,\ X=\prod\limits_{i=1}^{|\mathcal{E}|}q_i^{C_i}, \ Y=2^A3^B,$$
    $$ c_i=\tilde{c_i}+3C_i,\ a=a_0+3A,\ b=b_0+3B, \ 0\leq \tilde{c_i}, b_0, a_0\leq 2,\ a\geq 2,\ b\text{ satisfies \eqref{b equation}},\ c_i\geq 0.$$
    The only equations with a solution correspond to $(u,n)\in\{(115, 6), (358, 6), (601, 6), (48, 12),(84, 96), (91, 96), \\(172, 192), (901, 192), (552, 288), (361, 576), (766, 1536), (372, 3072)\}.$
    Note that for all these cases, we have $\gcd(n-1, 2u+2n-1)=1$. So we find the set $\mathcal{E}$ corresponding to each pair $(u,n)$, along with the factorisations of $2u+2n-1$ and $4n+2u-1$.
    \begin{center}
    \scalebox{0.8}{
    \begin{tabular}{|c|c|c|}
    \hline
    $(u, n)$ & $\mathcal{E}$ & Factorisation of $2u + 2n - 1$ \\
    \hline
    $(115, 6)$ & $\{3, 233\}$ & $241$ \\
    $(358, 6)$ & $\{3, 719\}$ & $727$ \\
    $(601, 6)$ & $\{3, 5, 241\}$ & $1213$ \\
    $(48, 12)$ & $\{3, 11\}$ & $7 \cdot 17$ \\
    $(84, 96)$ & $\{3, 19\}$ & $359$ \\
    $(91, 96)$ & $\{3, 5, 37\}$ & $373$ \\
    $(172, 192)$ & $\{3, 347\}$ & $727$\\
    $(901, 192)$ & $\{3, 5, 19\}$ & $5 \cdot 19 \cdot 23$  \\
    $(552, 288)$ & $\{3, 41\}$ & $23 \cdot 73$ \\
    $(361, 576)$ & $\{3, 5, 29\}$ & $1873$ \\
    $(766, 1536)$ & $\{3, 5, 307\}$ & $4603$ \\
    $(372, 3072)$ & $\{3, 83\}$ & $71 \cdot 97$ \\
    \hline
    \end{tabular}}
    \end{center}
    As $\mathcal{S}(\xi)\subseteq \mathcal{E}$, we have $\gcd(\xi, 2u+2n-1)=1$, except for the pair $(901, 192)$. By Corollary \ref{corollary for d2=1}, as $n$ are all even, we have $\xi=4n+2u-1$ for all $(u,n)$ except when $(u,n)=(901, 192)$ and $\gcd(\xi, 2u+2n-1)\neq 1$. As $3\mid n$ and as $\operatorname{Rad}\left(\frac{n}{2^{\nu_2(n)}}\right)\mid \xi$, we have $\xi\equiv 0\pmod{3}$. That is, $2u\equiv1\pmod{3}$. But note that $2u\equiv0\pmod{3}$ or $2u\equiv2\pmod{3}$ for all the cases of $u$ under consideration. Hence $\xi\neq 4n+2u-1$ and we can consider the case $(u,n)=(901, 192)$ and $\gcd(\xi, 2u+2n-1)=19$.
    
    In the case $(u,n)=(901, 192)$, we then have $\gcd(\xi, 2u+2n-1)=19$ and $\gcd(n-1, 2u+2n-1)=1$. As $\nu_{19}(2u+2n-1)=1$, from \eqref{definition of d1d2}, we have $d_2=19$, and $n_2=115$ and  as $n-1=191$ with $191\notin\mathcal{E}$, we have $d_1=1$ and $n_1=191$.  But by Proposition \ref{zero}, $\xi=4n+2u-1+\frac{(n-1)(2u+2n-1)}{d_1d_2}\gamma= 2569+21965\gamma$, $\gamma\in 2\mathbb Z$, which is a contradiction since by Lemma \ref{szego}, we have $0\leq \xi\leq (4n+2u+3)+((4n+2u+3)^2-(2u+1)^2+1)^{\frac{1}{2}}< 4409$. 
     Hence the proof.

\section*{Concluding Remarks:}
    The techniques described in this work can be extended naturally to larger values of $u$, and the bound $u\leq 1000$ is not intended to be sharp. Rather, the present results demonstrate how explicit irreducibility results can be pushed across a much larger range of $u$.

\section*{Acknowledgements}
     The first-named author is highly grateful to Birla Institute of Science and Technology for providing a PhD fellowship. 

\section*{ORCID}
     \noindent Drishya T. Das-\url{https://orcid.org/0009-0009-1996-8277}
     
     \noindent Saranya G. Nair-\url{https://orcid.org/0000-0002-2148-9074}
     
\bibliography{Bibliography}
\bibliographystyle{ws-jaa}
\end{document}